\documentclass[a4paper,reqno,12pt]{amsart}
\usepackage{amsmath, amssymb, eucal, amscd, amstext, verbatim, enumerate, color, comment, mathrsfs}

\newtheorem{thm}{Theorem}[section]
\newtheorem{lem}[thm]{Lemma}
\newtheorem{eg}[thm]{Example}
\newtheorem{prop}[thm]{Proposition}
\newtheorem{cor}[thm]{Corollary}
\newtheorem{defn}[thm]{Definition}
\newtheorem{rem}[thm]{Remark}
\newtheorem{ntn}[thm]{Notation}

\newtheorem{thm2}{Theorem}

\newtheorem{rem2}[thm2]{Remark}

\numberwithin{equation}{section}

\newcommand{\smnoind}{\smallskip\noindent}

\newcommand{\vN}{\mathrm{vN}}

\newcommand{\sa}{{\rm sa}}

\newcommand{\mq}{\mathbf{q}}

\newcommand{\mi}{\mathrm{i}}

\newcommand{\JWS}{\mathrm{JW}^*}
\newcommand{\JW}{\mathrm{JW}}
\newcommand{\I}{\mathrm{I}}

\newcommand{\RP}{\mathbb{R}^+}

\newcommand{\BC}{\mathbb{C}}

\newcommand{\BN}{\mathbb{N}}
\newcommand{\BR}{\mathbb{R}}
\newcommand{\BM}{\mathbb{M}}
\newcommand{\BP}{\mathbf{P}}
\newcommand{\BS}{\mathbf{S}}
\newcommand{\BB}{\mathbf{B}}

\newcommand{\RC}{\mathrm{C_R}}

\newcommand{\RCC}{\mathrm{R_c^\BC}}
\newcommand{\JC}{\mathrm{C_J}}

\newcommand{\CR}{\mathcal{R}}
\newcommand{\CS}{\mathcal{S}}
\newcommand{\CA}{\mathcal{A}}
\newcommand{\CB}{\mathcal{B}}

\newcommand{\D}{{\not\approx}}

\newcommand{\CH}{\mathcal{H}}
\newcommand{\CK}{\mathcal{K}}

\newcommand{\CF}{\mathcal{F}}

\newcommand{\KI}{\mathfrak{I}}

\newcommand{\KS}{S_\mathbf{n}}

\newcommand{\KB}{\mathfrak{B}}

\newcommand{\bs}{\mathbf{s}}

\newcommand{\fd}{\mathbf{d}}
\newcommand{\ba}{\mathbf{a}}

\newcommand{{\univ}}{\mathbf{u}}

\begin{document}
\title{Ortho-sets, diametral relations and von Neumann algebras}

\author{Chi-Keung Ng}

\address[Chi-Keung Ng]{Chern Institute of Mathematics and LPMC, Nankai University, Tianjin 300071, China.}
\email{ckng@nankai.edu.cn; ckngmath@hotmail.com}



\date{\today}

\begin{abstract}
In the literature, there is a version of ``quantum set theory'' studied under the name ortho-sets (also known as orthogonality spaces).
An ortho-set is a set $X$ equipped with a so-called q-distinctness relation $\neq_\mathrm{q}$.
In this article, we will introduce and study a version of ``non-commutative probability measures'' (called q-states) and two versions of ``non-commutative function algebras'' on ortho-sets. 

More precisely, given a Hilbert space $\mathcal{H}$, a $\mathfrak{B}(\mathcal{H})^+$-valued q-state on an ortho-set $(X,\neq_\mathrm{q})$ is a map $\alpha: X \to \mathfrak{B}(\mathcal{H})^+$ such that for every ``maximal pairwise q-distinct subset'' $D\subseteq X$, the weak$^*$-sum $\sum_{x\in D}\alpha(x)$ converges to the identity operator on $\mathcal{H}$. 
Furthermore, we define an ortho-representation of $(X, \neq_\mathrm{q})$ to be a map $\mu$ from $X$ to the ortho-lattice of projections on $\CH$ such that the images of two q-distinct elements of $X$ are orthogonal, and the supremum $\bigvee_{x\in E}\mu(x)$ for every ``ortho-dense subset'' $E\subseteq X$ is the identity operator on $\CH$. 
We will show, in a constructive way, that the universal real von Neumann algebra, $\mathrm{vN}_{\mathbb{R}}(X)$, for ortho-representations exists.
Since $\mathrm{vN}_{\mathbb{R}}(X)$ is generated by the images of elements of $X$ under a universal ortho-representation, this algebra can be seen as a form of non-commutative function algebra on $(X,\neq_\mathrm{q})$. 

For a complex von Neumann algebra $M$, denote by $S_\mathbf{n}(M)$ its normal state space, and equip it with a q-distinctness relation (called the diametral relation) associated with the metric $\mathbf{d}_M$ on $S_\mathbf{n}(M)$ induced from the predual norm. 
When $M$ has no type $\mathrm{I}_2$ summand, we obtain canonical bijections: 
\begin{itemize}
	\item from the set of $\mathfrak{B}(\mathcal{H})^+$-valued q-states on the ortho-set $S_\mathbf{n}(M)$ to the set of normal unital positive linear maps from $M$ to $\mathfrak{B}(\mathcal{H})$;

	\item from the collection of projection-valued q-states on the ortho-set $S_\mathbf{n}(M)$ to the collection of normal unital Jordan $^*$-representations of $M$.
\end{itemize}
Moreover, when $M$ has no type $\mathrm{I}_1$ and type $\mathrm{I}_2$ summands, 
\begin{itemize}
	\item there is a canonical real-linear $^*$-isomorphism from $M$ onto $\mathrm{vN}_{\mathbb{R}}(S_\mathbf{n}(M))$; in other words, we \emph{reconstruct} $M$ as a real von Neumann algebra from the ortho-set $S_\mathbf{n}(M)$ (note that the ortho-set structure is much weaker than the metric $\mathbf{d}_M$).  
\end{itemize}
\end{abstract}
\maketitle

\bigskip

\section{Introduction}

\medskip

\subsection{Motivation}
It has long been observed by physicists that there are certain theoretical limits in the precision of measurements. 
In this respect, one may regard two points as ``quantumly distinct'' 
if the measurement of the distance between them is greater than a certain fixed amount. 
We may model this as follows. 
Given a metric space $(X, \fd)$ and a fixed positive number $r$, we consider the following \emph{q-distinctness relation with gap $r$}:
\begin{equation*}\label{eqt:def-tol-rel}
\D_{\fd,r}:=\big\{(x,y)\in X\times X:\fd(x,y)\geq r\big\}
\end{equation*}
(observe that it is exactly the complement of the tolerance relation as studied in \cite{CvS} and \cite{Soss}). 
Clearly, $\D_{\fd,r}$ is a symmetric and anti-reflexive (also known as irreflexive) relation. 

\medskip

As in \cite{DN}, we call a symmetric and anti-reflexive (irreflexive) relation on a set a \emph{(general) q-distinctness relation}. 
Sets equipped with (general) q-distinctness relations have been studied. 
They were named \emph{orthogonality spaces} in \cite{PV22, PV23,Vet} and were named \emph{ortho-sets} in \cite{DN,EPV,Vet22}. 
Note that ortho-sets can be seen as a version of ``quantum sets''.
The name ortho-set does not come from a specific form of orthogonality, but from its connection with ortholattices. 
In fact, as shown in Lemma 2.4(a) and Proposition 2.7(a) of \cite{DN}, given an ortho-set, the collection of all its ortho-subsets, as defined in \cite[Definition 2.1]{DN}, forms a complete ortholattice. 
Conversely, all complete ortholattices come from ortho-sets in this manner.

\medskip

The notion of a (general) q-distinctness relation appears very often in quantum physics. 
For example, the uncertainty relation gives an ortho-set. 
In fact, suppose that $X$ is the product of the momentum space and the position space of a given particle.
Then the measurements of the position and the momentum of that particle at two different times will satisfy the uncertainty relation, and the point in the product space $X\times X$ corresponding to these measurements belongs to the q-distinctness relation on $X$ given by the uncertainty relation. 

\medskip

On the other hand, two states in a quantum system will be considered as really distinct if they are orthogonal, and this orthogonality relation is again symmetric and anti-reflexive (irreflexive). 
More precisely, if $M$ is the von Neumann algebra representing a quantum system, two normal states $\omega$ and $\chi$ on $M$ are said to be \emph{orthogonal} if their support projections are orthogonal. 
This induces a q-distinctness relation on the set $\KS(M)$ of all normal states on $M$. 

\medskip

It can be shown that every q-distinctness relation $\CR\subseteq Y\times Y$ on a set $Y$ gives rise to a bounded metric space. 
More precisely, one can define a metric $\fd^\CR$ on $Y$ as follows 
$$\fd^\CR(x,y) := \begin{cases}
	2 & \text{ if } (x,y)\in \CR;\\
	1 & \text{ if } (x,y) \notin \CR \text{ and }x\neq y\\
	0 & \text{ if }x=y 
\end{cases}.$$
The corresponding q-distinctness relation with gap $2$ coincides with the original relation $\CR$. 
Since ``the gap for this q-distinctness relation'' is the diameter of $\fd^\CR$, this q-distinctness relation is called the \emph{diametral relation} on the bounded metric space $(Y,\fd^\CR)$ (see \cite{LNW-diam}).

\medskip

The above tells us that an ortho-set/orthogonality space is precisely a set equipped with the diametral relation induced by a bounded metric defined on it.

\medskip

In \cite{LNW}, the ortho-set coming from the diametral relation on the bounded metric space $\mathbf{S}_{M^+}$ of positive norm one elements of a von Neumann algebra $M$ was studied. 
It was shown in \cite[Lemma 4.1]{LNW} that a singleton subset of $\mathbf{S}_{M^+}$ is an ortho-subset if and only if the element in this singleton subset is a projection. 
Moreover, when $M$ has no type $\I_2$ summand, one can use the ortho-set $\mathbf{S}_{M^+}$ to identify $M$ up to a Jordan $^*$-isomorphism (see \cite[Proposition 4.5]{LNW}). 

\medskip
The primary objective of this article is to study the ortho-set given by the diametral relation on the normal state space $\KS(M)$ of $M$. 
It turns out that this diametral relation is the same as the orthogonality relation as stated above (see also \eqref{eqt:q-dist-vs-orth}). 
Nevertheless, we will present most of the theory in this article in terms of diametral relations on bounded metric spaces, instead of the more abstract equivalence notion of ortho-sets. 
In fact, it seems more natural to present the theory of ``product ortho-sets'' as in Section \ref{sec:prod-ortho-sets} using diametral relations.

\medskip

In this article, we will define the following (see the second half of this Introduction for the motivation behind them): 
\begin{itemize}
	\item a version of ``non-commutative probability measures'' on ortho-sets, as well as 
	\item two versions of ``non-commutative function algebras'' on ortho-sets
\end{itemize}
and will study them in the case of normal state spaces of von Neumann algebras equipped with diametral relations. 

\medskip

In particular, when $M$ has no type $\I_2$ summand, we will give a bijection between our version of ``non-commutative probability measures'' (which will be called q-states) on the normal state space of $M$ and normal unital positive linear maps from $M$ to bounded linear operators on Hilbert spaces. 
Furthermore, we will show that complex von Neumann algebras without type $\I_1$ and type $\I_2$ summands are real $^*$-isomorphic to a version of ``non-commutative function algebras'' of their normal state spaces.

\medskip

There is another motivation for the study of ``non-commutative function algebras'' on normal state spaces, which is related to an early work of Kadison and its later development. 
More precisely, for a complex von Neumann algebra $M$, Kadison's function representation (see \cite{Kad65}) tells us how to reconstruct the Banach space $M_\sa$ through the metric 
$$\fd_M(\omega, \chi):= \|\omega -\chi\|_{M_*} \qquad (\omega, \chi\in \KS(M))$$
\emph{together with} the affine structure on the set $\KS(M)$. 
Later on, a direct way to recover the Jordan product on $M_\sa$ in this reconstruction, from the affine structure on $\KS(M)$ was given in \cite{AS}. 
On the other hand, it was shown recently in \cite[Theorem 5.11(a)]{Mori} (see also \cite[Corollary 5.3]{CN} and \cite[Proposition 10]{LNW}) that for complex von Neumann algebras $M$ and $N$, any metric preserving bijection from $(\KS(M), \fd_M)$ onto $(\KS(N), \fd_N)$ is induced by a Jordan isomorphism from $N_\sa$ to $M_\sa$.

\medskip

In contrast to the above, by using two versions of ``non-commutative function algebras'', we obtain a way to \emph{reconstruct} from the ortho-set structure on $\KS(M)$ (which is much weaker than $\fd_M$): 
\begin{itemize}
	\item the $JW$-algebra $M_\sa$, when $M$ has no type $\I_2$ summand; 
	
	\item real von Neumann algebra structure on $M$, when $M$ has neither a type $\I_1$ nor a type $\I_2$ summand.
\end{itemize}

\medskip

\subsection{Descriptions of results in the article.}
Given a general metric space $(X, \fd_X)$ with diameter $2$, we consider the following \emph{diametral relation} on $X$: 
$$\D_{\fd_X}:= \big\{(x,y)\in X\times X: \fd_X(x,y) = 2\big\}.$$
As said above, $(X,\D_{\fd_X})$ is an ortho-set, and all ortho-sets come from metric spaces with diameter $2$ in this manner.

\medskip

We define ortho-representations of $X$ (see Definition \ref{defn:pres-Gel-sp}(c)) to be a map from $X$ to the ortho-lattice $\BP_\CH$ of projections of a Hilbert space $\CH$ such that 
\begin{enumerate}[\ \ \ \ \ (OR1).]
	\item the images of two q-distinct elements of $X$ are orthogonal;
	
	\item if $E\subseteq X$ is ortho-dense in the sense of Definition \ref{def:r-sep}(a) (i.e. $E$ is a ``big enough'' subset), then the supremum of images of elements in $E$ is the identity operator. 
\end{enumerate}

One can construct a unique $JW$-algebra $\JW(X)$ and a unique real von Neumann algebra $\vN_\BR(X)$ such that there is a map 
$$p_X:X\to \JW(X) \subseteq \vN_\BR(X)$$ 
satisfying the following universal properties: every ortho-representation of $(X,\D_{\fd_X})$ will ``factor through'' $(\JW(X), p_X)$ as well as $(\vN_\BR(X), p_X)$ (see Proposition \ref{prop:univ-JW}). 

\medskip

Since $\JW(X)$ and $\vN_\BR(X)$ are, respectively, the
$JW$-algebra and the real von Neumann algebra generated by $\{p_X(x): x\in X\}$ (see Definition \ref{defn:quan-funct}), and $p_X(x)$ can be thought of as the ``non-commutative delta-function'' at $x\in X$, we may regard $\JW(X)$ and $\vN_\BR(X)$ as two versions of ``non-commutative function algebras''. 
In fact, if an ordinary set $Z$ is considered as a discrete metric space under the metric taking only the values $0$ and $2$, then Example \ref{eg:JW-met}(a) tells us that $\JW(Z) = \vN_\BR(Z) = \ell^\infty(Z;\BR)$.

\medskip

Suppose that $(Y,\fd_Y)$ is another metric space with diameter $2$. 
If $\fd$ is the metric on the disjoint union $X\sqcup Y$ extending both $\fd_X$ and $\fd_Y$ that satisfies $\fd(x,y) = 2$ when $x\in X$ and $y\in Y$, then (see Proposition \ref{prop:direct-sum}) 
$$\vN_{\mathbb{R}}(X\sqcup Y) \cong \vN_{\mathbb{R}}(X)\oplus \vN_{\mathbb{R}}(Y).$$
Moreover, in the case when $\fd_X$ is the discrete metric and $\fd$ is the metric on $X\times Y$ defined by 
$$\fd\big((x_1,y_1),(x_2,y_2)\big) = \max \{\fd_X(x_1,x_2), \fd_Y(y_1,y_2) \},$$ 
we have
$$\vN_{\mathbb{R}}(X\times Y) \cong \ell^\infty(X;\BR)\bar\otimes^\BR \vN_{\mathbb{R}}(Y),$$
where $\ell^\infty(X;\BR)\bar\otimes^\BR \vN_{\mathbb{R}}(Y)$ is the real von Neumann algebra tensor product of $\ell^\infty(X;\BR)$ and $\vN_{\mathbb{R}}(Y)$ (see Proposition \ref{prop:prod}). 

\medskip

Let $\RCC(X)$ be the set of complex unitary equivalence classes of cyclic ortho-representations of $(X, \neq_\mq)$ (see Definition \ref{defn:pres-Gel-sp}(e)). 
For each subset $S\subseteq \RCC(X)$, 
\begin{quotation}
\it	one can construct a normal unital complex Jordan $^*$-representation $\Psi_S$ of the $JW^*$-algebra $\JW(\KS(M)) + \mi \JW(\KS(M))$. 

\end{quotation}

\medskip

On the other hand, let $\mathcal{D}:= \{D\subseteq X: \text{distinct elements in $D$ are q-distinct}\}$ (elements in $\mathcal{D}$ are called \emph{q-distinct} subsets). 
Then as in Definition \ref{defn:pres-Gel-sp}(a), a map $\alpha: X \to \KB(\CH)^+$ is called a $\KB(\CH)^+$-valued q-state on $(X, \neq_\mq)$ if 
\begin{itemize}
	\item for every maximal element $E$ (under inclusion) in $\mathcal{D}$, one has $w^*\text{-}\sum_{x\in E} \alpha(x) =1$. 
\end{itemize}
A $\KB(\CH)^+$-valued q-state can be seen as a ``$\KB(\CH)^+$-valued non-commutative probability measure'' on $(X,\neq_\mq)$. 
Observe that when $Z$ is an ordinary set (i.e., $\neq_\mq$ comes from a discrete metric) and $\CH = \BC$, then $\BC^+$-valued q-states on $(Z, \neq_\mq)$ are precisely probability measures on $Z$. 

\medskip

The set $X^\#$ of all $\BC^+$-valued q-states on $X$ is a bounded metric space under a canonical metric $\fd_X^\#$, called the ``diametral dual'' of $X$. 
The ortho-set associated with the diametral dual $(X^\#,\fd_X^\#)$ can be regarded as the ``dual ortho-set'' of the ortho-set $X$ (see Definition \ref{defn:pres-Gel-sp}(b)). 

\medskip

Now, consider $M$ to be a complex von Neumann algebra having no type $\I_2$ summand. 
The solution of the Mackey-Gleason problem (see \cite{Chr,Glea,Pszk,Yea83,Yea84} and \cite{BW92}) tells us that every $\KB(\CH)^+$-valued q-state on the projection lattice $\BP_M$ of $M$, considered as an ortho-set via the orthogonality relation,  extends to a normal unital positive complex-linear map from $M$ to $\KB(\CH)$. 
By using this, we will show in Theorem \ref{thm:ext-Mack-Glea} that 
\begin{quotation}
\it for a von Neumann algebra $M$ with no type $\I_2$ summand, there exists a bijection between the set of normal unital positive complex-linear maps from $M$ to $\KB(\CH)$ and the set of $\KB(\CH)^+$-valued q-states on $\KS(M)$.
\end{quotation}
Note that some work is needed to obtain the above, because, in general, the canonical map from the normal state space to the projection lattice (sending a normal state to its support projection) is neither injective nor surjective. 
From the above, one obtains bijections amongst the following for a von Neumann algebra $M$ having no type $\I_2$ summand (Proposition \ref{prop:cyc-rep}):
\begin{itemize}
	\item normal unital Jordan $^*$-representations of $M$;
	
	\item ortho-representations of $\KS(M)$; 
	
	\item $\KB(\CH)^+$-valued q-states on $\KS(M)$ that take projection values. 
\end{itemize}
The above is the first step toward the following result, which will be established in Theorem \ref{thm:recover-J}, Corollary \ref{cor:recover-alg} and Corollary \ref{cor:normal-st}.

\medskip

\begin{thm2}\label{thm2:main}
Let $M\not\cong \BC$ be a complex von Neumann algebra with no type $\I_2$ summand. 

\smnoind
(a) $M_\sa$ is Jordan isomorphic to $\JW(\KS(M))$.

\smnoind
(b) If, in addition, $M$ has no abelian summand, then $M$ is real $^*$-isomorphic to $\vN_\BR(\KS(M))$.

\smnoind
(c) Every complex von Neumann algebra that is real $^*$-isomorphic to $M$ will be complex $^*$-isomorphic to $\Psi_S\big(\JW(\KS(M)) + \mi \JW(\KS(M))\big)$ for a subset $S\subseteq \RCC(\KS(M))$.

\smnoind
(d) There is a bijection from $\KS(M)$ onto its diametral dual $\KS(M)^\#$ that preserves the diametral relations of the two bounded metric spaces. 
\end{thm2}

\medskip

Part (d) above tells us that the ortho-set $\KS(M)$ is self-dual (see Remark \ref{rem:normal-st}), when $M$ has no type $\I_2$ summand.

\medskip

We remark that one cannot get a complex $^*$-isomorphism in part (b) above, because when two complex von Neumann algebras are real $^*$-isomorphic, their metric spaces of normal states are the same. 
Observe also that the requirements concerning type $\I_1$ and type $\I_2$ summands in the above are mild, because for an arbitrary complex von Neumann algebra $N$, the von Neumann algebra $\BM_3(N)$ will not have a type $\I_1$ summand nor a type $\I_2$ summand. 

\medskip

Nevertheless, the assumption of $M$ not having a type $\I_2$ summand is a real obstruction for parts (a) and (b) of Theorem \ref{thm2:main} (see Example \ref{eg:counter-main}(a)), while the extra assumption of $M$ not having a type $\I_1$ summand is a real obstruction for part (b) (see Example \ref{eg:counter-main}(b)). 

\medskip

\begin{rem2}
(a) Since the recovering process of the real von Neumann algebra structure is constructive, it is natural to ask whether one can recover normal real $^*$-homomorphisms between two complex von Neumann algebras from certain ``ortho-maps'' between their normal state spaces. 
This question will be studied in a follow-up work. 

\smnoind
(b) In another work (\cite{Ng-Gelf-transf}), we study ``non-commutative topology'' on ortho-sets, and obtain a generalized Gelfand theorem that reconstructs the self-adjoint part of a $C^*$-algebra (as a $JB$-algebra) from its Gelfand spectrum (as defined in \cite{DN}). 
\end{rem2}

\bigskip

\section{Notation and preliminary}

\medskip

In this section, we will present some terminology and notation. 

\medskip

\begin{ntn}
(a) All metric spaces in this article have more than one element. 

\smnoind
(b) All Hilbert spaces in this article are over the complex field, unless otherwise specified.
\end{ntn}

\medskip

Let $\CH$ be a Hilbert space. 
A non-zero \emph{real} (respectively, \emph{complex}) \emph{von Neumann algebra} is a weak$^*$-closed real (respectively, complex) $^*$-subalgebra of $\KB(\CH)$ that contains the identity operator $1$ (notice that it makes no difference whether one uses real Hilbert spaces or complex Hilbert spaces to define real von Neumann algebras). 
A real weak$^*$-closed subspace $B$ of the self-adjoint part $\KB(\CH)_\sa$ is called a non-zero \emph{$JW$-algebra} if $1\in B$ and 
\begin{equation}\label{eqt:def-Jord-prod}
a\circ b:= (ab+ba)/2\in B \qquad (a,b\in B).
\end{equation}
For more information on $JW$-algebras, the reader may consult standard textbooks; e.g., \cite{AS,HS}. 

\medskip

For $JW$-algebras $B$ and $C$, a real-linear map $\Phi: B \to C$ is a \emph{Jordan homomorphism} if 
$$\Phi(a\circ b) = \Phi(a)\circ \Phi(b)\qquad (a,b\in B).$$ 
Moreover, a Jordan homomorphism is said to be \emph{normal} if it is weak$^*$-continuous. 
A normal Jordan homomorphism $\pi: B \to \KB(\CH)_\sa$ will be called a \emph{normal Jordan representation} of $B$ on $\CH$. 
Furthermore, a complex $^*$-linear map $\Psi: M\to N$ between complex von Neumann algebras $M$ and $N$ is called a \emph{Jordan $^*$-homomorphism} if $\Psi|_{M_\sa}$ is a Jordan homomorphism. 

\medskip

We will denote the lattice of projections of a $JW$-algebra $B$ by $\BP_B$. 
We also set $\BP_\CH := \BP_{\KB(\CH)_\sa}$ as well as $\BP_M := \BP_{M_\sa}$, for a complex von Neumann algebra $M$.
 
\medskip

Recall that for a real von Neumann algebra $A$, there is a unique complex von Neumann algebra structure on the algebra complexification $A\otimes_\BR \BC$.
The resulting complex von Neumann algebra is called the \emph{von Neumann algebra complexification} of $A$ and will be denoted by $A_\BC$. 

\medskip

Let us also recall two notions of tensor products of von Neumann algebras (see, e.g., \cite[Definition 2.5]{Wier}).

\medskip

\begin{defn}\label{def:max-von-Neum-ten-prod}
	(a) Let $\CA$ and $\CB$ be complex (respectively, real) von Neumann algebras.
	Suppose that $\CA\bar\otimes^\BC_{\max} \CB$ (respectively, $\CA\bar\otimes^\BR_{\max} \CB$) is a complex (respectively, real) von Neumann algebra containing the algebraic tensor product $\CA\odot^\BC \CB$ (respectively, $\CA\odot^\BR \CB$) as a $^*$-subalgebra such that for every pair 
	$$\phi:\CA\to \KB(\CH)\quad \text{and} \quad \psi:\CB\to \KB(\CH)$$ 
	of normal unital complex (respectively, real) $^*$-representations on a Hilbert space $\CH$ with commuting ranges, the induced $^*$-representation $\phi\odot^\BC \psi: \CA\odot^\BC \CB\to \KB(\CH)$ (respectively, $\phi\odot^\BR \psi: \CA\odot^\BR \CB\to \KB(\CH)$) extends uniquely to a normal unital complex (respectively, real) $^*$-representation of $\CA\bar\otimes^\BC_{\max} \CB$ (respectively, $\CA\bar\otimes^\BR_{\max} \CB$). 
	Then $\CA\bar\otimes^\BC_{\max} \CB$ (respectively, $\CA\bar\otimes^\BR_{\max} \CB$) is called the \emph{maximal complex von Neumann algebra tensor product} (respectively, \emph{maximal real von Neumann algebra tensor product}) of $\CA$ and $\CB$. 
	
	\smnoind
	(b) Let $\CA$ and $\CB$ be real von Neumann algebras, and $\CA_\BC$ and $\CB_\BC$ be their von Neumann algebra complexifications. 
	We denote by $\CA\bar\otimes^\BR \CB$ the real von Neumann subalgebra of the usual (i.e., spatial) complex von Neumann algebra tensor product $\CA_\BC\bar\otimes^\BC \CB_\BC$ generated by the images of $\CA$ and $\CB$, and call it the \emph{real (spatial) von Neumann tensor product} of $\CA$ and $\CB$. 
\end{defn}

\medskip

The above are the analogues of the maximal $C^*$-tensor product and the minimal $C^*$-tensor product in the case of von Neumann algebras. 
As in the case of $C^*$-algebras, there exist normal surjective $^*$-homomorphisms from the maximal tensor products as in part (a) above to the corresponding spatial tensor products in part (b) above.

\medskip

The existence of $\CA\bar\otimes^\BC_{\max} \CB$ was established in \cite{Wier}. 
In the real case, one can establish the existence of $\CA\bar\otimes^\BR_{\max} \CB$ by considering the set of unitary equivalence classes of pairs $\phi:\CA\to \KB(\CH)$ and $\psi:\CB\to \KB(\CH)$ of normal unital real $^*$-representations with commuting ranges such that the complex $^*$-subalgebra generated by $\phi(\CA)\psi(\CB)$ acts cyclicly on $\CH$ (i.e., there exists $\xi\in \CH$ such that the action of this $^*$-subalgebra on $\xi$ gives a norm-dense subspace of $\CH$). 

\medskip

In the above, maximal real von Neumann algebra tensor products are defined via real $^*$-representations on complex Hilbert spaces, but the definition remains the same if one uses real Hilbert spaces instead. 

\medskip

Let us also give the following real analogue of \cite[Theorem 4.2]{Wier}.

\medskip

\begin{lem}\label{lem:max-ten-prod}
	Let $X$ be a set and $\CB$ be a real von Neumann algebra. 
	One has $\ell^\infty(X;\BR) \bar\otimes^\BR_{\max}\CB = \ell^\infty(X;\BR) \bar\otimes^\BR \CB$. 
\end{lem}
\begin{proof}
	Let $\CH$ be a Hilbert space.
	Suppose that $\phi:\ell^\infty(X,\BR)\to \KB(\CH)$ and $\psi:\CB\to \KB(\CH)$ are normal unital real $^*$-representations with commuting ranges. 
	Since $\CH$ is a complex Hilbert space, there exists a pair of normal unital complex $^*$-representations 
	$$\phi_\BC:\ell^\infty(X,\BC)\to \KB(\CH)\quad \text{and} \quad \psi_\BC:\CB_\BC\to \KB(\CH)$$ 
	with commuting ranges that extend $\phi$ and $\psi$, respectively. 
	\cite[Theorem 4.2]{Wier} implies 
	$$\ell^\infty(X;\BC) \bar\otimes^\BC_{\max}\CB_\BC = \ell^\infty(X;\BC) \bar\otimes^\BC \CB_\BC.$$
	Hence, $\phi_\BC \odot^\BC \psi_\BC$ extends uniquely to a normal unital complex $^*$-representation 
	$$\pi: \ell^\infty(X;\BC) \bar\otimes^\BC \CB_\BC\to \KB(\CH).$$ 
	The restriction $\pi|_{\ell^\infty(X;\BR)\bar \otimes^\BR \CB}$ is then a normal unital real $^*$-representation extending $\phi \odot^\BR \psi$, and the uniqueness follows from the weak$^*$-density of $\ell^\infty(X;\BR)\odot^\BR \CB$ in $\ell^\infty(X;\BR)\bar \otimes^\BR \CB$. 
\end{proof}

\medskip

We end this section with the following simple well-known fact.

\medskip

\begin{prop}\label{real-von-Neum-subalg}
	Let $M$ be a complex von Neumann algebra without type $\I_1$ summand. 
	Then the real von Neumann subalgebra of $M$ generated by $M_\sa$ is $M$ itself. 
\end{prop}

\medskip

In fact, since $M$ does not have an abelian summand, it is a direct sum of algebras of the form $\BM_n(N)$, where $n\geq 2$ and $N$ is a complex von Neumann algebra (see, e.g., \cite{Dye}). 
This, together with the following two relations (as well as an iteration on the second one), shows that the real von Neumann subalgebra $M_0$ generated by $M_\sa$ is $M$ itself:
\begin{equation*}\label{eqt:getting-i}
	\begin{pmatrix}
		\mathrm{i} & 0\\
		0 & 0
	\end{pmatrix}
	=
	\begin{pmatrix}
		0 & \mathrm{i}\\
		-\mathrm{i} & 0
	\end{pmatrix}
	\begin{pmatrix}
		0 & 1\\
		1 & 0
	\end{pmatrix}
	\begin{pmatrix}
		1 & 0\\
		0 & 0
	\end{pmatrix}
	\in M_0
	\quad \text{and} \quad
	\begin{pmatrix}
		0 & 0\\
		0 & \mathrm{i}
	\end{pmatrix}
	=
	\begin{pmatrix}
		0 & 1\\
		1 & 0
	\end{pmatrix}
	\begin{pmatrix}
		\mathrm{i} & 0\\
		0 & 0
	\end{pmatrix}
	\begin{pmatrix}
		0 & 1\\
		1 & 0
	\end{pmatrix}
	\in M_0. 
\end{equation*}

\bigskip

\section{Ortho-representations of ortho-sets}

\medskip

In this section, we consider bounded metric spaces (with more than one element). 
Through rescaling, we will assume that the diameters of all metric spaces are $2$. 
Let us begin our discussion by introducing the notion of ortho-representations of bounded metric spaces / ortho-sets. 

\medskip

\begin{defn}\label{def:r-sep}
	Let $(X,\fd_X)$ be a metric space with diameter $2$. 

\smnoind
(a) A non-empty subset $E\subseteq X$ is said to be \emph{ortho-dense} if no element in $X$ has distance $2$ from all elements in $E$. 

\smnoind	
(b) A non-empty subset $S\subseteq X$ is said to be \emph{q-distinct} if $\fd_X(x,y) = 2$ for distinct elements $x,y\in S$. 
\end{defn}

\medskip

Clearly, the two notions above depend only on the diametral relation on $X$. 
Thus, they are actually defined for the ortho-set $(X,\D_{\fd_X})$ (and all ortho-sets are of this form; see the Introduction). 
Note that the name ``ortho-dense subset'' comes from the fact that $E\subseteq X$ is ortho-dense if and only if the smallest ortho-subset of $X$ (see \cite[Definition 2.1]{DN}) containing $E$ is $X$ itself.

\medskip

\begin{defn}\label{defn:pres-Gel-sp}
	Let $(X,\fd)$ be a metric space with diameter $2$, and $\CH$ be a Hilbert space.

\smnoind
(a) A map $\alpha:X\to \KB(\CH)^+$ is called a \emph{$\KB(\CH)^+$-valued q-state} on $X$ if 
\begin{itemize}
	\item $\sum_{d\in D} \alpha(d) = I_\CH$ (i.e., the net of finite sums of elements in $\{\alpha(d):d\in D\}$ weak$^*$-converges to the identity operator), for every ortho-dense and q-distinct subset $D\subseteq X$. 
	
\end{itemize}
When $\CH =\BC$, we call $\alpha$ a \emph{q-state} on $X$. 
On the other hand, we say that a $\KB(\CH)^+$-valued q-state $\alpha:X\to \KB(\CH)^+$ is a \emph{$\BP_\CH$-valued q-state} on $X$ if $\alpha(X)\subseteq \BP_\CH$. 

\medskip

\smnoind
(b) The set $X^\#$ of all q-states on $X$ is a bounded metric space, under the metric $\fd_X^\#$ given by $\fd_X^\#(\alpha, \beta) := {\sup}_{x\in X} |\alpha(x) - \beta(x)|$, and $(X^\#, \fd_X^\#)$ is called the \emph{diametral dual} of $(X,\fd_X)$. 

\smnoind
	(c) A map $\mu:X\to \BP_\CH$ is called an \emph{ortho-representation} if 
	\begin{itemize}
		\item for $x,y\in X$ with $\fd(x,y) = 2$, the two projections $\mu(x)$ and $\mu(y)$ are orthogonal; 
	
		\item for any ortho-dense subset $E\subseteq X$, the supremum $\bigvee \mu(E)$ in $\BP_\CH$ is $I_\CH$. 	
	\end{itemize}
			
	\smnoind
	(d) Two ortho-representations $\mu:X\to \BP_{\CH_\mu}$ and $\nu:X\to \BP_{\CH_\nu}$ are said to be \emph{complex unitarily equivalent} if there is a complex-linear bijective isometry $U:\CH_\mu \to \CH_\nu$ with
	$\nu(x) = U\mu(x)U^{-1}$ ($x\in X$). 	
	The complex unitary equivalence class containing $\mu$ is denoted by $[\mu]^\BC$. 
		
	\smnoind
	(e) An ortho-representation $\mu:X\to \BP_\CH$ is said to be \emph{cyclic} if the complex $^*$-subalgebra $A_\mu$ generated by $\mu(X)$ \emph{acts cyclicly} on $\CH$, in the sense that there exists $\xi\in \CH$ such that $A_\mu\xi$ is norm-dense in $\CH$.
		Denote by $\RCC(X)$ the collection of all complex unitary equivalence classes of cyclic ortho-representations of $X$. 
\end{defn}

\medskip

Again, the notions of $\KB(\CH)^+$-valued q-states and  ortho-representations depend only on the diametral relation on $X$, and they are actually defined for ortho-sets. 
Notice that the definition of ortho-representation does not involve the addition operation  on $\KB(\CH)$.
When $\BP_\CH$ is replaced by some other ortholattices, we get a notion of ortho-maps (see a later work). 

\medskip

Notice that if $\alpha:X\to \RP$ is a q-state, then $\alpha(x) \in [0,1]$ ($x\in X$). 
Therefore, $X^\#$ can be regarded as a subset of the closed unit ball of $\ell^\infty(X;\BR)$, and $\fd_X^\#$ is the metric induced from the norm on $\ell^\infty(X;\BR)$. 
Therefore, the diameter of $(X^\#, \fd_X^\#)$ is at most $1$.

\medskip

From now on, for a bounded metric space $(X,\fd)$ with diameter $2$, we put 
$$\delta(X):= \{x\in X: \fd(x,y) = 2, \text{ for some }y\in X\};$$
i.e., it is the collection of elements in $X$ that are q-distinct from other elements in $X$. 
By the definition, $X\setminus \delta(X) = \big\{x\in X: \{x\}$ is an ortho-dense subset of $X \big\}$. 

\medskip

For a q-state $\alpha:X\to \RP$ and an ortho-dense q-distinct subset $D\subseteq X$, the subset 
$$\{d\in D: \alpha(d)\neq 0 \}$$ 
is always countable. 
However, $\{x\in X: \alpha(x)\neq 0 \}$ may not be countable, in general.

\medskip

\begin{eg}\label{eg:delta-empty}
Suppose that $(X,\fd)$ is a bounded metric space with $\delta(X) = \emptyset$ and $X$ being uncountable; for example, when $X$ is the open interval $(0,2)$, equipped with the Euclidean metric.
If $\mu:X\to \BP_\CH$ is an ortho-representation, then $\mu(X) = \{1\}$, because the subset $\{x\}\subseteq X$ is ortho-dense for each $x\in X$.  
Consequently, there is only one cyclic ortho-representation of $(X,\fd)$ up to complex unitary equivalence, and its underlying Hilbert space is $\BC$. 
Similarly, the only $\KB(\CH)^+$-valued q-state on $X$ is the map that sends all elements in $X$ to the identity operator. 
Thus, the diametral dual of $(X,\fd)$ is a singleton set. 
\end{eg}

\medskip

\begin{prop}\label{prop:rest-bddy}
	Let $(X,\fd)$ be a bounded metric space with diameter $2$ such that $\delta(X)\neq \emptyset$. 
Suppose that $\CH$ is a Hilbert space.

\smnoind
(a) $\mu\mapsto \mu|_{\delta(X)}$ is a bijection from the set of ortho-representations (respectively, cyclic ortho-representations) of $X$ on $\CH$ onto the set of ortho-representations (respectively, cyclic ortho-representations) of $\delta(X)$ on $\CH$. 

\smnoind
(b) $\alpha\mapsto \alpha|_{\delta(X)}$ is a bijection from the set of $\KB(\CH)^+$-valued q-states on $X$ onto the set of $\KB(\CH)^+$-valued q-states on $\delta(X)$. 
\end{prop}
\begin{proof}
	Without loss of generality, we assume that $X\neq \delta(X)$. 
	The following statement concerning a subset $E\subseteq X$ is obvious:
	\begin{quote}
	$E$ is an ortho-dense subset of $X$ if and only if either $E \not\subseteq \delta(X)$ or $E$ is an ortho-dense subset of $\delta(X)$. 
	\end{quote}
	
	\smnoind
	(a) The above statement implies that a map $\mu:X\to \BP_\CH$ is an ortho-representation if and only if $\mu(x) = 1$ for every $x\in X\setminus \delta(X)$, and $\mu|_{\delta(X)}$ is an ortho-representation of $\delta(X)$ (notice that if $\fd(x,y) = 2$, then $x,y\in \delta(X)$). 
	Consequently, $\mu\mapsto \mu|_{\delta(X)}$ is a bijection from ortho-representations of $X$ to ortho-representations of $\delta(X)$. 
		
	Furthermore, if $A$ is the complex $^*$-subalgebra generated by $\mu(\delta(X))$, then the statement in the beginning of this proof tells us that the complex $^*$-subalgebra generated by $\mu(X)$ is $A + \BC 1$. 
	Thus, if $\mu|_{\delta(X)}$ is cyclic, then so is $\mu$. 
	Conversely, assume that $\mu$ is cyclic. 
	Take an ortho-dense and q-distinct subset $E\subseteq \delta(X)$, and denote by $\CF$ the collection of non-empty finite subsets of $E$. 
	As $E$ is an ortho-dense subset of $X$ and projections in $\{\mu(x):x\in E\}$ are orthogonal, we know from $\bigvee \mu(E) =1$ that $\big\{\sum_{x\in F}\mu(x)\xi\big\}_{F\in \CF}$ will converge to $\xi$ in norm for any $\xi\in \CH$. 
	Now, since $A+\BC 1$ acts cyclicly on $\CH$, we see that $A$ acts cyclicly on $\CH$.

\smnoind
(b) By the statement in the beginning of this proof, 
\begin{quote}
	$D\subseteq X$ is an ortho-dense and q-distinct subset of $X$ if and only if either $D = \{x\}$ for some $x\in X\setminus \delta(X)$ or $D$ is an ortho-dense and q-distinct subset of $\delta(X)$. 
\end{quote}
Hence, a map $\alpha:X\to \KB(\CH)^+$ is a $\KB(\CH)^+$-valued q-state on $X$ if and only if $\alpha(x) = 1$ for each $x\in X\setminus \delta(X)$ and $\alpha|_{\delta(X)}$ is a $\KB(\CH)^+$-valued q-state on $\delta(X)$. 
This gives the required conclusion. 
\end{proof}

\medskip

\begin{eg}\label{eg:irred=>cyclic}
(a) Suppose that $(X,\fd)$ is a discrete metric space; i.e. $\fd(X\times X) = \{0,2\}$. 
One has $\delta(X) = X$, and $X$ is the only ortho-dense subset of itself. 
A map $\alpha:X\to \KB(\CH)^+$ is a $\KB(\CH)^+$-valued q-state on $X$ if and only if 
the net $\{\sum_{x\in F}\alpha(x): F\subseteq X \text{ is a finite subset}\}$ weak$^*$-converges to the identity operator. 
The diametral dual $X^\#$ of $(X,\fd)$ is the set of probability measures defined on the $\sigma$-algebra of all subsets of $X$ with the metric $\fd^\#$ being the one induced from the norm on $\ell^\infty(X;\BR)$ (instead of the one on $\ell^1(X;\BR)$). 

On the other hand, $\mu:X\to \BP_\CH$ is an ortho-representation if and only if $\mu(x)\mu(y) = 0$ for $x\neq y$ in $X$ and $\bigvee_{x\in X} \mu(x) = 1$. 
Moreover, an ortho-representation $\mu:X\to \BP_\CH$ is cyclic if and only if for each $x\in X$, the projection $\mu(x)$ is either of rank one or zero and  $\CH$ is separable (it is because $\CH \cong \ell^2(\mu(X))$ and the cyclic vector in $\ell^2(\mu(X))$ has at most countable non-zero entries, while linear spans of elements in $\mu(X)$ acts ``diagonally'' on $\ell^2(\mu(X))$). 

Let $Y\subseteq X$ be an at most countable non-empty subset. 
Consider $\{e_y:y\in Y\}$ to be the standard basis of $\ell^2(Y)$.
Define $\nu^Y: X\to \BP_{\ell^2(Y)}$ by 
$$\nu^Y(z) := \begin{cases}
e_z & \text{ when } z\in Y\\
0 & \text{ otherwise.} 
\end{cases}$$
Then $\nu^Y$ is a cyclic ortho-representation of $X$. 
Conversely, if $\mu:X\to \BP_\CH$ is a cyclic ortho-representation, then $\mu$ is complex unitarily equivalent to $\nu^{X^\mu}$, where 
$X^\mu:=\{x\in X:\mu(x)\neq 0 \}$ (which is at most countable because $\CH$ is separable). 
These produce a bijection from $\RCC(X)$ onto the collection of at most countable non-empty subsets of $X$. 

\smnoind
(b) Let $n\geq 2$ be an integer and $X\subseteq \BR^n$ be the standard $n$-simplex, i.e., the convex subset spanned by $e_1:= (1,0,0,\dots,0)$, $e_2:=(0,1,0,\dots,0), \cdots, e_n:=(0,0,\dots,0,1)$, as well as $(0,0,0,\dots,0)$.  
We equip $X$ with the rescaling of the metric induced from the Euclidean norm so that the diameter of $X$ becomes $2$. 
Then
$$\delta(X) = \{e_1,e_2,\dots, e_n\}.$$
Note that $(\delta(X),\fd)$ is a discrete metric space. 
Therefore, Proposition \ref{prop:rest-bddy} and part (a) above produce a bijection between elements in $\RCC(X)$ and non-empty subsets of $\{e_1,e_2,\dots, e_n\}$. 
Moreover, there is a bijection from the set of q-states on $X$ onto the set of probability measures on the finite set $\{e_1,e_2,\dots, e_n\}$. 
\end{eg}

\medskip

\begin{ntn}
For each element $[\mu]^\BC$ in the set of equivalence classes $\RCC(X)$ as in Definition \ref{defn:pres-Gel-sp}(e), we fix a representative $\mu$ of $[\mu]^\BC$ with its underlying Hilbert space being denoted by $\CH_\mu$. 
We may sometimes write $\mu \in \RCC(X)$ instead of $[\mu]^\BC \in \RCC(X)$. 
\end{ntn}

\medskip

\begin{defn}\label{defn:quan-funct}
Let $(X,\fd)$ be a bounded metric space with diameter $2$. 
When $\RCC(X) = \emptyset$, put 
$$\JW(X):= \{0\}\quad \text{and} \quad \vN_\BR(X):= \{0\}.$$ 
Otherwise, define a map $p_X: X\to \prod_{\mu\in \RCC(X)} \BP_{\CH_\mu}$ by 
\begin{equation}\label{eqt:def-p-X}
p_X(x) := \big(\mu(x)\big)_{\mu\in \RCC(X)} \qquad (x\in X).
\end{equation}
We set $\JW(X)$ and $\vN_\BR(X)$ to be, respectively, the $JW$-subalgebra and the real von Neumann subalgebra of ${\bigoplus}_{\mu\in \RCC(X)}^{\ell_\infty} \KB(\CH_\mu)$ generated by 
$$\BP^X:=\big\{ p_X(x): x\in X \big\}.$$
In this case, $\JW(X)$ and $\vN_\BR(X)$ are called the \emph{universal $JW$-algebra} and the \emph{universal real von Neumann algebra} of $(X,\fd)$, respectively. 
\end{defn}

\medskip

Once again, the universal $JW$-algebra and the universal real von Neumann algebra depend only on the diametral relation of $X$, and they are actually defined for ortho-sets (since all ortho-sets come from diametral relations).

\medskip

One may regard $p_X(x)$ as a kind of ``non-commutative delta-function'' of $x\in X$.
Note, however, that when $\fd$ is discrete, the projection $\mu(x)$ is of rank one whenever the countable subset of $X$ corresponding to $\mu$ as in Example \ref{eg:irred=>cyclic}(a) contains the element $x$. 
Nevertheless, we get one projection $p_X(x)$ for each $x\in X$.

\medskip

\begin{rem}\label{rem:pX-diam-rep}
The map $p_X$ as in \eqref{eqt:def-p-X} is an ortho-representation of $X$ on ${\bigoplus}_{\mu\in \RCC(X)} \CH_\mu$. 
One may regard it as a universal ortho-representation, because of Proposition \ref{prop:univ-JW}(a) below. 
\end{rem}

\medskip

\begin{lem}\label{lem:JWX=JWdX}
Let $(X,\fd)$ be a bounded metric space. 

\smnoind
(a) $\JW(X)\subseteq \vN_\BR(X)_\sa$.

\smnoind
(b) If $\delta(X)\neq \emptyset$, then 
$\JW(\delta(X)) \cong \JW(X)$ and $\vN_\BR(\delta(X)) \cong \vN_\BR(X)$.
\end{lem}
\begin{proof}
(a) This follows from the fact that $\vN_\BR(X)_\sa$ is a $JW$-algebra.

\smnoind
(b) By Proposition \ref{prop:rest-bddy}(a) and its proof, we have ${\bigoplus}_{\mu\in \RCC(\delta(X))} \CH_\mu = {\bigoplus}_{\mu\in \RCC(X)} \CH_\mu$ as well as 
$\BP^X \subseteq \BP^{\delta(X)}\cup \{1\}\subseteq \BP^{X}\cup \{1\}$ (note that $p_X(x) = 1$ for $x\in X\setminus \delta(X)$). 
\end{proof}

\medskip

The universalities of $\JW(X)$ and $\vN_\BR(X)$ are shown in the following result. 

\medskip

\begin{prop}\label{prop:univ-JW}
Let $(X,\fd)$ be a bounded metric space with diameter $2$ such that $\RCC(X)\neq \emptyset$. 

\smnoind
(a) For an ortho-representation $\mu:X\to \BP_\CH$, there is a unique normal Jordan representation $\phi^\mu:\JW(X)\to \KB(\CH)_\sa$ and a unique normal real $^*$-representation $\psi^\mu:\vN_\BR(X)\to \KB(\CH)$ satisfying $\mu = \phi^\mu\circ p_X = \psi^\mu\circ p_X$. 

\smnoind
(b) If $B$ is a $JW$-algebra (respectively, a real von Neumann algebra) and $\iota: X \to \BP_B$ is a map satisfying 
\begin{itemize}
	\item $\iota(x) \iota(y) = 0$ whenever $x,y\in X$ with $\fd(x,y) = 2$ and 
	
	\item $\bigvee \iota(E) = 1$ whenever $E\subseteq X$ is an ortho-dense subset, 
\end{itemize}
then there is a unique normal unital Jordan homomorphism $\bar \iota:\JW(X)\to B$ (respectively, a unique normal unital real $^*$-homomorphism $\bar \iota:\vN_\BR(X)\to B$) with $\iota = \bar \iota\circ p_X$.
\end{prop}
\begin{proof}
Notice that the maps $\phi^\mu$ and $\psi^\mu$ as in part (a) are automatically unital, if they exist. 
Observe also that the maps $\phi^\mu$ and $\psi^\mu$ as well as the map $\bar \iota$ as in part (b) are uniquely determined, because $p_X(X)$ generates $\JW(X)$ and $\vN_\BR(X)$. 
Furthermore, if $\iota:X\to \BP_B$ is a map satisfying the two requirements as in part (b) and $B$ is a $JW$-subalgebra of $\KB(\CH)_\sa$ (respectively, a real von Neumann subalgebra of $\KB(\CH)$), then $\iota$ can be identified with an ortho-representation of $X$ on $\CH$. 
Hence, part (b) follows from part (a), and we will only establish the existence statement of part (a). 

Denote by $\vN_\BC(X)$ the complex von Neumann subalgebra of ${\bigoplus}_{\mu\in \RCC(X)}^{\ell_\infty} \KB(\CH_\mu)$ generated by $\BP^X$. 
We claim that there is a normal complex $^*$-representation $\chi^\mu: \vN_\BC(X) \to \KB(\CH)$ that satisfies $\mu = \chi^\mu\circ p_X$. 
Then the maps 
$$\psi^\mu:=\chi^\mu|_{\vN_\BR(X)}\quad \text{as well as} \quad \phi^\mu:=\chi^\mu|_{\JW(X)}$$ 
(observe that $\vN_\BR(X)\subseteq \vN_\BC(X)$ as $\vN_\BC(X)$ is a real von Neumann algebra)
will satisfy the corresponding requirements. 

To verify the above claim, let $A\subseteq \KB(\CH)$ be the complex $^*$-subalgebra generated by $\mu(X)$. 
Then $A$ acts non-degenerately on $\CH$, and 
Zorn's lemma gives a collection $\{\xi_i\}_{i\in \KI}$ of norm one vectors in $\CH$ such that $A \xi_i$ is orthogonal to $A \xi_j$ when $i\neq j$, and that 
$$\CH = {\bigoplus}_{i\in \KI} \overline{A \xi_i},$$
where $\overline{A \xi_i}$ is the norm closure of $A \xi_i$. 
For $i\in \KI$, since $\overline{A \xi_i}$ is $A$-invariant and $\xi_i\in \overline{A \xi_i}$ (as $\bigvee \mu(X) = 1$), we see that $\mu$ induces a cyclic ortho-representation $\mu_i$ of $X$ on $\overline{A \xi_i}$ such that 
$$\mu_i(x)\eta = \mu(x)\eta\qquad (x\in X; \eta\in \overline{A \xi_i}).$$ 
Fix $\nu\in \RCC(X)$.
Consider $\KI_\nu:= \big\{j\in \KI: [\mu_j]^\BC = [\nu]^\BC\big\}$.
For each $j\in \KI_\nu$, there is a complex-linear bijective isometry $U_j: \CH_\nu \to \overline{A \xi_j}$ satisfying
$\mu_j(x) = U_j \nu(x) U_j^{-1}$ ($x\in X$). 

When $\KI_\nu =  \emptyset$, we define $\Lambda_\nu$ to be the zero map from $\KB(\CH_\nu)$ to ${\bigoplus}_{i\in \KI}^{\ell_\infty} \KB(\overline{A \xi_i})$. 
When $\KI_\nu\neq \emptyset$, we define 
$\Lambda_\nu: \KB(\CH_\nu) \to {\bigoplus}_{j\in \KI_\nu}^{\ell_\infty} \KB(\overline{A \xi_j})\subseteq {\bigoplus}_{i\in \KI}^{\ell_\infty} \KB(\overline{A \xi_i})$ 
by 
$$\Lambda_\nu(T) := \big(U_j T U_j^{-1}\big)_{j\in \KI_\nu}\qquad (T\in \KB(\CH_\nu)).$$ 
The direct sum of $\Lambda_\nu$'s gives a normal unital complex $^*$-homomorphism 
$\Lambda: {\bigoplus}_{\nu\in \RCC(X)}^{\ell_\infty} \KB(\CH_\nu) \to {\bigoplus}_{i\in \KI}^{\ell_\infty} \KB(\overline{A \xi_i}).$
It is not hard to check that $\Lambda\circ p_X = \mu$ (note that for each $i\in \KI$, there exists a unique $\nu\in \RCC(X)$ with $i\in \KI_\nu$).
Consequently, $\chi^\mu:= \Lambda|_{\vN_\BC(X)}$ is the required map.   
\end{proof}

\medskip

\begin{eg}\label{eg:JW-met}
(a) Let $\fd:X\times X\to \{0,2\}$ be the discrete metric. 
By Example \ref{eg:irred=>cyclic}(a), for each $x\in X$, there exists $\mu\in \RCC(X)$ with $\mu(x)\neq 0$, and hence $p_X(x)\neq 0$. 
Moreover, since any two distinct elements in $\BP^X$ are orthogonal (see Remark \ref{rem:pX-diam-rep}), we know that 
$$\JW(X)= \vN_\BR(X)\cong \ell_\infty(X;\BR).$$  

\smnoind
(b) Let $X\subseteq \BR^n$ be the standard $n$-simplex (where $n\geq 2$), in the form as in Example \ref{eg:irred=>cyclic}(b). 
Then $\delta(X) = \{e_1,\dots,e_n\}$ and the induced metric is discrete. 
It follows from part (a) above as well as Lemma \ref{lem:JWX=JWdX}(c) that $$\JW(X)  = \vN_\BR(X)\cong \BR^n.$$  

\smnoind
(c) Let $X$ be a square in $\BR^2$ with the diameter of $X$ being $2$ (under the Euclidean metric). 
Let $a_1,a_2,a_3,a_4$ be the vertices of $X$ put in the ``clockwise ordering''. 
Then $\delta(X) = \{a_1,a_2,a_3,a_4\}$.
Note that  $\fd(a_i,a_j) = 2$ if and only if $\{i,j\} = \{1,3\}$ or $\{i,j\} = \{2,4\}$. 
Moreover, a subset $E\subseteq \delta(X)$ is ortho-dense if and only if it has more than one element. 
If $\CH$ is a Hilbert space and $p,q\in \BP_\CH$ satisfy
$$p\vee q = p\vee (1-q) = (1-p)\vee q = (1-p)\vee (1-q) =  1,$$ 
then the map $\mu:\delta(X)\to \BP_\CH$ given by  
$$\mu(a_1) =p, \quad \mu(a_2) =q, \quad \mu(a_3) = 1-p\quad  \text{and} \quad \mu(a_4) = 1-q$$ 
is an ortho-representation of $\delta(X)$. 
Conversely, every ortho-representation of $\delta(X)$ is of this form. 

Thus, we learn from the argument of Proposition \ref{prop:univ-JW} that the complex von Neumann algebra $\vN_\BC(X)$ is the universal complex von Neumann algebra generated by two projections $p_0$ and $q_0$ 
that are in \emph{position p}, in the sense that
$$p_0\wedge q_0 = p_0\wedge (1-q_0) = (1-p_0)\wedge q_0 = (1-p_0)\wedge (1-q_0) = 0.$$
Moreover,  $\vN_\BR(X)$ (respectively, $\JW(X)$) is the real von Neumann subalgebra (respectively, $JW$-subalgebra) of $\vN_\BC(X)$ generated by $p_0$ and $q_0$. 

\smnoind
(d) Let $X$ be a regular pentagon in $\BR^2$, equipped with the Euclidean metric such that the diameter of $X$ is $2$.
Let $b_1,b_2,b_3,b_4,b_5$ be the vertices of $X$ put in the ``clockwise ordering''. 
Then $\delta(X) = \{b_1,b_2,b_3,b_4,b_5\}$.
Moreover, $\{b_1,b_3\}$, $\{b_1,b_4\}$, $\{b_2,b_4\}$, $\{b_2,b_5\}$ and $\{b_3,b_5\}$ are all the q-distinct subsets of $\delta(X)$ (see Definition \ref{def:r-sep}(b)).
A parity argument convinces us that there is no ortho-representation for $X$. 
Thus, 
$$\JW(X) = \vN_\BR(X) = \{0\}.$$    

\smnoind
(e) Suppose that $\delta(X) = \emptyset$.
Then we know from Example \ref{eg:delta-empty} that $\JW(X) = \vN_\BR(X)\cong \BR$. 
\end{eg}

\medskip

In Section \ref{sec:von-Neum} below,  we will see  that $JW$-algebras of the form $\JW(X)$ include the self-adjoint parts of all complex von Neumann algebras not having a type $\I_2$ summand. 
Furthermore, real von Neumann algebras of the form $\vN_\BR(X)$ include all complex von Neumann algebras having neither type $\I_1$ nor type $\I_2$ summand. 

\medskip

Before giving these two results, let us first present the universal real and the universal complex von Neumann algebras of two common constructions on bounded metric spaces.

\bigskip

\section{Disjoint unions and Cartesian  products of ortho-sets}\label{sec:prod-ortho-sets}

\medskip

In this section, we will consider disjoint unions and direct products of ortho-sets / bounded metric spaces. 
Notice that these two constructions can be presented more naturally when one sees ortho-sets as bounded metric spaces. 

\medskip

Let us first consider the easier case of the disjoint union. 

\medskip

\begin{prop}\label{prop:direct-sum}
Let $(X,\fd_X)$ and $(Y, \fd_Y)$ be bounded metric spaces  with diameter  $2$. 
Consider $\fd_{X\sqcup Y}$ to be the metric on the disjoint union $X\sqcup Y$ extending both $\fd_X$ and $\fd_Y$ such that 
$$\fd_{X\sqcup Y}(x,y) = 2\qquad (x\in X; y\in Y).$$ 

\smnoind
(a) $\JW(X\sqcup Y) = \JW(X)\oplus \JW(Y)$ and $\vN_\BR(X\sqcup Y) = \vN_\BR(X)\oplus \vN_\BR(Y)$. 

\smnoind
(b) For $\alpha\in X^\#$, $\beta\in Y^\#$ and $t\in [0,1]$, we define $t\alpha\oplus (1-t)\beta:X\sqcup Y\to [0,1]$ by 
$$(t\alpha\oplus (1-t)\beta)(x) := t\alpha(x) \quad  \text{and} \quad (t\alpha\oplus (1-t)\beta)(y) := (1-t)\beta(y) \quad (x\in X;y\in Y).$$
Then $(X\sqcup Y)^\# = \big\{t\alpha\oplus (1-t)\beta: \alpha\in X^\#, \beta\in Y^\#, t\in [0,1] \big\}$. 
\end{prop}
\begin{proof}
It is easy to see that $T\subseteq X\sqcup Y$ is an ortho-dense subset (see Definition \ref{defn:pres-Gel-sp}) if and only if $T\cap X$ is an ortho-dense subset of $X$ and $T\cap Y$ is an ortho-dense subset of $Y$. 
On the other hand, a subset $T\subseteq X\sqcup Y$ is q-distinct (see Definition \ref{defn:pres-Gel-sp}) if and only if both $T\cap  X$ and $T\cap Y$ are q-distinct. 

\smnoind
(a) Let $\mu:X\to \BP_{\CH_1}$ and $\nu:Y\to \BP_{\CH_2}$ be cyclic ortho-representations. 
Define $\mu\oplus \nu:X\sqcup Y\to \BP_{\CH_1\oplus \CH_2}$ by
$$\mu\oplus \nu(x) := \mu(x)\oplus 0 \quad (x\in X) \qquad  \text{and} \qquad \mu\oplus \nu(y) := 0\oplus \nu(y) \quad (y\in Y).$$ 
The sentences in the beginning of the proof tell us that $\mu\oplus \nu$ is an ortho-representation of $X\sqcup Y$. 
If $A_\mu$ and $A_\nu$ are the complex $^*$-subalgebras generated by $\mu(X)$ and $\nu(Y)$, respectively, then $A_\mu \oplus A_\nu$ is the complex $^*$-subalgebra generated by $\mu\oplus \nu(X\sqcup Y)$. 
Thus, $\mu\oplus \nu$ is a cyclic ortho-representation. 

Conversely, suppose that $\lambda: X\sqcup Y \to \BP_\CH$ is a cyclic ortho-representation. 
We set 
$$p:= \bigvee \lambda(X)\in \BP_\CH \qquad \text{and}\qquad q:= \bigvee \lambda(Y)\in \BP_\CH.$$ 
As $\lambda(x)\lambda(y) =0$ when $x\in X$ and $y\in Y$, we know that $pq =0$. 
Moreover, since $X\sqcup Y$ is an ortho-dense subset of itself, we know that $p\vee q =1$.
Hence, $q = 1-p$. 
Denote 
$$\CH_X:= p\CH \quad \text{and} \quad \CH_Y:= (1-p)\CH.$$
Then $\lambda$ induces two maps $\lambda_X:X\to \BP_{\CH_X}$ and $\lambda_Y:Y\to \BP_{\CH_Y}$, via truncations. 
It is not hard to check, via the first sentence in the beginning of this proof, that $\lambda_X$ and $\lambda_Y$ are ortho-representations of $X$ and $Y$, respectively (observe that if $S$ is an ortho-dense subset of $X$, then $S\cup Y$ is an ortho-dense subset of $X\sqcup Y$), satisfying $\lambda = \lambda_X\oplus \lambda_Y$. 
As in the above, one has $A_{\lambda_X}\oplus A_{\lambda_Y} = A_{\lambda}$ and hence both $\lambda_X$ and $\lambda_Y$ are cyclic. 

Therefore, one may identify 
$${\bigoplus}_{\lambda\in \RCC(X\sqcup Y)}^{\ell_\infty} \KB(\CH_\lambda) 
= {\bigoplus}_{\mu\in \RCC(X)}^{\ell_\infty} \KB(\CH_\mu) \oplus {\bigoplus}_{\nu\in \RCC(Y)}^{\ell_\infty} \KB(\CH_\nu),$$
under which, $p_{X\sqcup Y}(x) = p_X(x)\oplus 0$ when $x\in X$ and $p_{X\sqcup Y}(y) = p_Y(y)\oplus 0$ when $y\in Y$. 
This produces the required conclusions concerning $\JW(X\sqcup Y)$ and $\vN_\BR(X\sqcup Y)$. 

\smnoind
(b) By the two facts in the beginning of this proof, $t\alpha\oplus (1-t)\beta\in (X\sqcup Y)^\#$ when $\alpha\in X^\#$, $\beta\in Y^\#$ and $t\in [0,1]$. 
Consider $\gamma\in (X\sqcup Y)^\#$. 
Let $E\subseteq X$ and $F\subseteq Y$ be ortho-dense and q-distinct subsets. 
The statements in the beginning of this proof imply that  $E\cup F$ is an ortho-dense and q-distinct subset of $X\sqcup Y$.
We define 
$$t_0:= {\sum}_{x\in E} \gamma(x).$$ 
Suppose that $E'\subseteq X$ is another ortho-dense and q-distinct subset. 
Then we know from 
$${\sum}_{x\in E} \gamma(x) + {\sum}_{y\in F} \gamma(y) = 1 = {\sum}_{x\in E'} \gamma(x) + {\sum}_{y\in F} \gamma(y)$$
that ${\sum}_{x\in E'} \gamma(x) = t_0.$
From this, we also see that if $t_0\neq 0$, then 
$$\alpha_\gamma(x) := \gamma(x)/t_0\qquad (x\in X)$$
is a q-state on $X$. 
Similarly, if $t_0\neq 1$, then 
$\beta_\gamma(y) := \gamma(y)/(1-t_0)$ ($y\in Y$) is a q-state on $Y$.
If $t_0\in (0,1)$, then 
$$\gamma = t_0 \alpha_\gamma \oplus (1-t_0)\beta_\gamma.$$  
On the other hand, if $t_0 = 0$, then $\gamma = 0 \alpha \oplus 1\beta_\gamma$, for any $\alpha\in X^\#$. 
In the same way, if $t_0 = 1$, then $\gamma = 1\alpha_\gamma \oplus 0 \beta$, for any $\beta\in Y^\#$. 
\end{proof}

\medskip

Notice that the diametral relation $\D_{\fd_{X\sqcup Y}}$ depends only on $\D_{\fd_X}$ and $\D_{\fd_Y}$, but not $\fd_X$ nor $\fd_Y$. 
Therefore, one may consider the above as a result concerning disjoint unions of ortho-sets.

\medskip

By the definition,  the metric $\fd_{X\sqcup Y}^\#$ is given by 
\begin{eqnarray*}
	\lefteqn{\fd_{X\sqcup Y}^\#\big(t_1\alpha_1\oplus (1-t_1)\beta_1, t_2\alpha_2\oplus (1-t_2)\beta_2\big) = }\\
	& \quad \quad \quad & \max\big\{ {\sup}_{x\in X} |t_1\alpha_1(x) - t_2\alpha_2(x)|, {\sup}_{y\in Y} |(1-t_1)\beta_1(y) - (1-t_2)\beta_2(y)| \big\}
\end{eqnarray*}
($\alpha_1,\alpha_2\in X^\#$, $\beta_1,\beta_2\in Y^\#$, $t_1,t_2\in [0,1]$). 

\medskip

Next,  we will consider Cartesian products of bounded metric spaces. 
Define a metric $\fd_{\max}$ on the direct product set $X\times Y$ as 
\begin{equation}\label{eqt:def-max-metric}
\fd_{\max}\big((x_1,y_1), (x_2,y_2)\big): = \max\big\{\fd_X(x_1,x_2),\fd_Y(y_1,y_2)\big\} \qquad (x_1,x_2\in X; y_1,y_2\in Y).
\end{equation}
Again, the diametral relation $\D_{\fd_{\max}}$ depends only on the diametral relations $\D_{\fd_X}$ and $\D_{\fd_Y}$. 
Thus, one may regard $(X\times Y, \D_{\fd_{\max}})$ as the product of the ortho-sets $(X,\D_{\fd_X})$ and $(Y,\D_{\fd_Y})$. 

\medskip

Denote $\pi_X:X\times Y\to X$ and $\pi_Y:X\times Y \to Y$ as the coordinate maps. 
For a subset $S\subseteq X\times Y$, we set
$$S_x:= \{y\in Y: (x,y)\in S\}\qquad (x\in \pi_X(S)).$$

\medskip

\begin{lem}\label{lem:diam-rep-of-prod}
(a) Let $S\subseteq X\times Y$. 
If $\pi_X(S)$ is an ortho-dense subset of $X$ and $S_x$ is an ortho-dense subset of $Y$ for every $x\in \pi_X(S)$, then $S$ is an ortho-dense subset of $X\times Y$.

\smnoind
(b) Let $\lambda:X\times Y \to \BP_\CH$ be an ortho-representation of $(X\times Y, \fd_{\max})$.
Pick an ortho-dense and q-distinct subset $F\subseteq Y$, and set $\mu_\lambda:X\to \BP_\CH$ as
$$\mu_\lambda(u):= {\bigvee}_{y\in F} \lambda(u,y)  \quad (u\in X).$$
Then $\mu_\lambda$ is independent of the choice of $F$ and is an ortho-representation of $(X,\fd_X)$. 

\smnoind
(c) Suppose that $\fd_X$ is discrete. 
If $S\subseteq X\times Y$ is an ortho-dense subset, then $\pi_X(S) = X$ and $S_x$ is an ortho-dense subset of $Y$ for each $x\in X$. 
\end{lem}
\begin{proof}
(a) Suppose on the contrary that there is $(u,v)\in X\times Y$ with 
$$\fd_{\max}\big((u,v), (x,y)\big) = 2 \qquad ((x,y)\in S).$$ 
As $\pi_X(S)$ is an ortho-dense subset, one can find $x_0\in \pi_X(S)$ such that $\fd_X(u,x_0) < 2$. 
Moreover, since $S_{x_0}$ is an ortho-dense subset, $\fd_Y(v,y_0) <2$ for some $y_0\in S_{x_0}$. 
However, these give the contradiction that $\fd_{\max}\big((u,v), (x_0,y_0)\big) < 2$. 

\smnoind
(b) Fix $u\in X$. 
Let us first show that the projection $\mu_\lambda(u)\in \BP_\CH$ is  independent of the choice of $F$. 
In fact, let $F'$ be another ortho-dense and q-distinct subset of $Y$, and $E_u$ be an ortho-dense and q-distinct subset of $X$ containing $u$. 
Denote
$$S := \{u\}\times F' \cup (E_u\setminus \{u\})\times F \quad  \text{and} \quad T:= E_u\times F.$$ 
Then $S$ and $T$ are q-distinct subsets, and part (a) above tells us that both $S$ and $T$ are ortho-dense subsets of $X\times Y$. 

Consequently, $\lambda(x_1,y_1)$ is orthogonal to $\lambda(x_2,y_2)$ when $(x_1,y_1)$ and $(x_2,y_2)$ are distinct elements of $S$.
Moreover,  ${\bigvee}_{(x,y)\in S} \lambda(x,y)= 1$. 
From these, we know that 
$${\bigvee}_{y\in F'} \lambda(u,y) = 1 - {\bigvee}_{x\in E_u\setminus \{u\}}{\bigvee}_{y\in F} \lambda(x,y).$$
Replacing $S$ by  $T$, we also have ${\bigvee}_{y\in F} \lambda(u,y) = 1 - {\bigvee}_{x\in E_u\setminus \{u\}}{\bigvee}_{y\in F} \lambda(x,y)$.
These give 
$${\bigvee}_{y\in F} \lambda(u,y) = {\bigvee}_{y\in F'} \lambda(u,y)$$
as required. 

Next, we show that $\mu_\lambda$ is an ortho-representation. 
In fact, if $u_1,u_2\in X$ with $\fd_X(u_1,u_2) = 2$, then every element in $\{u_1\}\times F$ has distance $2$ from all elements in $\{u_2\}\times F$. 
Hence, $\mu_\lambda(u_1)\mu_\lambda(u_2) = 0$. 
Furthermore, if $E_0$ is an ortho-dense subset of $X$, then $E_0\times F$ is an ortho-dense subset of $X\times Y$ (see part (a) above). 
These imply that 
$${\bigvee} \mu_\lambda(E_0) = {\bigvee}_{x\in E_0}{\bigvee}_{y\in F}\lambda(x,y) = 1,$$
and the proof for this part is completed. 

\smnoind
(c) If there exists $u_0\in X\setminus \pi_X(S)$, then $\fd_X(u_0,x) = 2$ for all $x\in \pi_X(S)$ (as $\fd_X$ is discrete), and hence $(u_0,v_0)$ will have distance $2$ from all elements in $S$, for an arbitrary choice of an element $v_0\in Y$, which is a contradiction. 
On the other hand, if $S_{x_0}$ is not an ortho-dense subset of $Y$ for some $x_0\in X$, then there exists $y_0\in Y$ with $\fd_Y(y_0,y) =2$ for all $y\in S_{x_0}$, and $(x_0,y_0)$ will have distance $2$ from all elements in $S$ (notice that $\fd_X(x_0,x) = 2$ when $x\in X\setminus \{x_0\})$, which is a contradiction. 
\end{proof}

\medskip

\begin{prop}\label{prop:prod}
Let $(X,\fd_X)$ and $(Y, \fd_Y)$ be bounded metric spaces  with diameter $2$ such that $X$ is discrete. 
If we equip $X\times Y$ with the metric $\fd_{\max}$ as in \eqref{eqt:def-max-metric}, then 
$$\vN_\BR(X\times Y) \cong \ell^\infty(X,\BR)\bar\otimes^\BR \vN_\BR(Y).$$ 
\end{prop}
\begin{proof}
Let $\lambda:X\times Y \to \BP_\CH$ be an ortho-representation.
Then Lemma \ref{lem:diam-rep-of-prod}(b) gives ortho-representations 
$\mu_\lambda: X\to \BP_\CH$ and $\nu_\lambda:Y\to \BP_\CH$ such that 
\begin{equation}\label{eqt:def-mu-lambda}
\mu_\lambda(u)= {\bigvee}_{y\in F} \lambda(u,y)  \quad (u\in X) \qquad \text{and} \qquad \nu_\lambda(v)= {\bigvee}_{x\in E} \lambda(x,v) \quad (v\in Y),
\end{equation}
for any ortho-dense and q-distinct subset $E\subseteq X$ and any ortho-dense and q-distinct subset $F\subseteq Y$. 

Fix $(u,v)\in X\times Y$.
We choose ortho-dense and q-distinct subsets $E_u\subseteq X$ and $F_v\subseteq Y$ containing $u$ and $v$, respectively. 
Since $E_u\times F_v$ is q-distinct, we know that $\lambda(x_1,y_1)$ is orthogonal to $\lambda(x_2,y_2)$ when $(x_1,y_1)$ and $(x_2,y_2)$ are distinct elements of $E_u\times F_v$. 
This implies that the projection
$${\bigvee}_{y\in F_v} \lambda(u,y) = \lambda(u,v) + {\sum}_{y\in F_v\setminus \{v\}} \lambda(u,y)$$
commutes with ${\bigvee}_{x\in E_u} \lambda(x,v) = \lambda(u,v) + {\sum}_{x\in E_u\setminus \{u\}} \lambda(x,v)$, and their product is  $\lambda(u,v)$.
In other words, 
\begin{equation}\label{eqt:comm}
\mu_\lambda(u)\nu_\lambda(v) = \lambda(u,v) = \nu_\lambda(v)\mu_\lambda(u).
\end{equation}

By Proposition \ref{prop:univ-JW}(a), one can find normal unital real $^*$-representations $\Phi_\lambda: \vN_\BR(X) \to \KB(\CH)$ and $\Psi_\lambda: \vN_\BR(Y) \to \KB(\CH)$ with
\begin{equation}\label{eqt:mu-Phi+nu-Psi}
	\mu_\lambda = \Phi_\lambda\circ p_X\quad \text{and} \quad \nu_\lambda = \Psi_\lambda\circ p_Y. 
\end{equation}
Denote by $B_\mu$ and $B_\nu$ the real $^*$-subalgebras generated by $\mu_\lambda(X)$ and $\nu_\lambda(Y)$, respectively. 
Then \eqref{eqt:mu-Phi+nu-Psi} tells us  that $B_\mu$ and $B_\nu$ are weak$^*$-dense in $\Phi_\lambda(\vN_\BR(X))$ and $\Psi_\lambda(\vN_\BR(Y))$, respectively. 
Therefore, \eqref{eqt:comm} ensures that $\Phi_\lambda$ and $\Psi_\lambda$ have commuting ranges, and hence one can find (see Definition \ref{def:max-von-Neum-ten-prod}(a)) a normal unital real $^*$-representation $\Phi_\lambda\otimes \Psi_\lambda: \vN_\BR(X)\bar\otimes_{\max}^\BR \vN_\BR(Y)\to \KB(\CH)$ such that 
$$(\Phi_\lambda\otimes \Psi_\lambda)(a\otimes b) = \Phi_\lambda(a)\Psi_\lambda(b) \qquad (a\in \vN_\BR(X); b\in \vN_\BR(Y)).$$

On the other hand, Proposition \ref{prop:univ-JW}(a) also produces a normal unital real $^*$-representation $\Theta_\lambda: \vN_\BR(X\times Y) \to \KB(\CH)$ satisfying
\begin{equation}\label{eqt:Theta-lambda}
\Theta_\lambda\circ p_{X\times Y}= \lambda.
\end{equation}
By \eqref{eqt:comm}, the real $^*$-subalgebra $B_\mu B_\nu$ is a weak$^*$-dense $^*$-subalgebra of $\Theta_\lambda(\vN_\BR(X\times Y))$. 
These imply that 
\begin{equation}\label{eqt:image-Phi-otimes-Psi}
(\Phi_\lambda\otimes \Psi_\lambda)\big(\vN_\BR(X)\bar\otimes_{\max}^\BR \vN_\BR(Y)\big) = \Theta_\lambda\big(\vN_\BR(X\times Y)\big).
\end{equation}

As in Remark \ref{rem:pX-diam-rep}, the map $p_{X\times Y}$ is an ortho-representation of $X\times Y$ on ${\bigoplus}_{\mu\in \RCC(X\times Y)} \CH_\mu$,  
and the normal unital real $^*$-homomorphism  
$$\Theta_{p_{X\times Y}}: \vN_\BR(X\times Y) \to \KB\big({\bigoplus}_{\mu\in \RCC(X)} \CH_\mu\big),$$ 
given by Proposition \ref{prop:univ-JW}(a) will be the inclusion map.
In this case, the corresponding real $^*$-representation 
\begin{equation}\label{eqt:Phi-otimes-Psi-surj}
	\Phi_{p_{X\times Y}}\otimes \Psi_{p_{X\times Y}}: \vN_\BR(X)\bar\otimes_{\max}^\BR \vN_\BR(Y) \to \vN_\BR(X\times Y)
\end{equation}
given by  \eqref{eqt:image-Phi-otimes-Psi} becomes a surjective normal unital real $^*$-homomorphism.

Furthermore, Equalities \eqref{eqt:mu-Phi+nu-Psi}, \eqref{eqt:comm}  and \eqref{eqt:Theta-lambda} imply that, for $x\in X$ and $y\in Y$, one has 
\begin{align*}
    \Theta_\lambda\big(\Phi_{p_{X\times Y}}\otimes \Psi_{p_{X\times Y}}\big(p_X(x)\otimes p_Y(y)\big)\big)
    & =  \Theta_\lambda\big(\mu_{p_{X\times Y}}(x)\nu_{p_{X\times Y}}(y)\big)
     =  \Theta_\lambda(p_{X\times Y}(x,y))\\
    & =  \lambda(x,y)
     =  \mu_\lambda(x)\nu_\lambda(y)
     =  (\Phi_\lambda\otimes \Psi_\lambda)\big(p_X(x)\otimes p_Y(y)\big).
\end{align*}
This means that 
\begin{equation}\label{eqt:Theta-lambda-circ-Phi-times-Psi}
\Theta_\lambda\circ (\Phi_{p_{X\times Y}}\otimes \Psi_{p_{X\times Y}}) = \Phi_\lambda\otimes \Psi_\lambda.
\end{equation}

Since $\fd_X$ is discrete, we have $\vN_\BR(X) = \ell_\infty(X,\BR)$ (see Example \ref{eg:JW-met}(a)).
Thus, Lemma \ref{lem:max-ten-prod} tells us that 
$$\vN_\BR(X) \otimes_{\max}^\BR \vN_\BR(Y) = \ell_\infty(X,\BR) \bar\otimes^\BR \vN_\BR(Y).$$
Consequently, in order to verify the equality in the statement, it remains to show that $\Phi_{p_{X\times Y}}\otimes \Psi_{p_{X\times Y}}$ as in \eqref{eqt:Phi-otimes-Psi-surj} is injective. 

For this, let us consider a faithful normal unital real $^*$-representation 
$$\Gamma: \ell_\infty(X,\BR)\bar\otimes^\BR \vN_\BR(Y) \to \KB(\CK).$$
Define $\mu_\Gamma: X\to \BP_\CK$ and $\nu_\Gamma:Y \to \BP_\CK$ as 
\begin{equation}\label{eqt:def-mu-and-nu}
\mu_\Gamma(x) := \Gamma\big(p_X(x)\otimes 1\big) \quad \text{and} \quad \nu_\Gamma(y):= \Gamma\big(1\otimes p_Y(y)\big) \qquad (x\in X; y\in Y).
\end{equation}
If $y_1,y_2\in Y$ with $\fd_Y(y_1,y_2) = 2$, then $\nu_\Gamma(y_1)\nu_\Gamma(y_2) = 0$ (since $p_Y(y_1) p_Y(y_2) = 0$). 
Moreover, if $F\subseteq Y$ is an ortho-dense subset, then $\bigvee_{y\in F} p_Y(y) = 1$ (see Remark \ref{rem:pX-diam-rep}), which gives $\bigvee_{y\in F} \nu_\Gamma(y) = 1$. 
The same is true for $\mu_\Gamma$. 
Thus, $\mu_\Gamma$ and $\nu_\Gamma$ are ortho-representations of $X$ and $Y$ with commuting ranges. 

Next, we define $\lambda_\Gamma:X\times Y\to \BP_\CK$ by 
\begin{equation}\label{eqt:def-lambda-Gamma}
\lambda_\Gamma(x,y) := \mu_\Gamma(x)\nu_\Gamma(y)\qquad (x\in X; y\in Y).
\end{equation}
Obviously, if $\fd_{\max}\big((x_1,y_1), (x_2,y_2)\big) = 2$, then 
$$\lambda_\Gamma(x_1,y_1)\ \! \lambda_\Gamma(x_2,y_2) = \mu_\Gamma(x_1)\mu_\Gamma(x_2)\nu_\Gamma(y_1)\nu_\Gamma(y_2) = 0.$$
Suppose that $S\subseteq X\times Y$ is an ortho-dense subset.
By Lemma \ref{lem:diam-rep-of-prod}(c), one has  
\begin{align*}
{\bigvee}_{(x,y)\in S}\lambda_\Gamma(x,y)
& = {\bigvee}_{x\in \pi_X(S)}{\bigvee}_{y\in S_x} \lambda_\Gamma(x,y)\\
& = {\bigvee}_{x\in X}\mu_\Gamma(x) {\bigvee}_{y\in S_x} \nu_\Gamma(y) = 1.
\end{align*}
These verify that $\lambda_\Gamma$ is an ortho-representation of $X\times Y$. 
By \eqref{eqt:def-mu-lambda}, we have 
\begin{equation}\label{eqt:mu-lambda-Gamma}
\mu_{\lambda_\Gamma}= \mu_\Gamma \qquad \text{and} \qquad \nu_{\lambda_\Gamma}= \nu_\Gamma.
\end{equation}

Finally, if we put $\lambda_\Gamma$ into the construction as in the first part of this proof, then we see from Equalities \eqref{eqt:mu-Phi+nu-Psi}, \eqref{eqt:mu-lambda-Gamma}, \eqref{eqt:def-lambda-Gamma} and  \eqref{eqt:def-mu-and-nu}   that 
$(\Phi_{\lambda_\Gamma}\otimes \Psi_{\lambda_\Gamma})(p_X(x)\otimes p_Y(y)) = \Gamma(p_X(x)\otimes p_Y(y))$
for $x\in X$ and $y\in Y$. 
Consequently,
$$\Theta_{\lambda_\Gamma}\circ (\Phi_{p_{X\times Y}}\otimes \Psi_{p_{X\times Y}}) = \Phi_{\lambda_\Gamma}\otimes \Psi_{\lambda_\Gamma} = \Gamma$$ 
(see \eqref{eqt:Theta-lambda-circ-Phi-times-Psi}). 
The injectivity of $\Gamma$ will then ensure that $\Phi_{p_{X\times Y}}\otimes \Psi_{p_{X\times Y}}$ is injective. 
\end{proof}

\medskip

In the case when $\fd_X$ is not discrete (i.e., the ortho-set $(X,\D_{\fd_X})$ is not an ordinary set), we see from \eqref{eqt:Phi-otimes-Psi-surj} that $\vN_\BR(X\times Y)$ is a quotient real von Neumann algebra of $\vN_\BR(X)\bar\otimes_{\max}^\BR \vN_\BR(Y)$ under the surjection $\Phi_{p_{X\times Y}}\otimes \Psi_{p_{X\times Y}}$. 
However, we do not know whether $\Phi_{p_{X\times Y}}\otimes \Psi_{p_{X\times Y}}$ is injective in general.

\bigskip

\section{From complex von Neumann algebras to bounded metric spaces and back}\label{sec:von-Neum}

\medskip

In this section, we will consider the metric $\fd_M$ on the set $\KS(M)$ of normal states of a complex von Neumann algebra $M$  induced by the norm 
on the predual of $M$. 
Notice that $\delta(\KS(M))$ will be the set of all  non-faithful normal states on $M$. 

\medskip

We say that a normal Jordan representation $\pi:M_\sa \to \KB(\CH)_\sa$ is \emph{cyclic} if the complex $^*$-subalgebra  generated by $\pi(M_\sa)$ acts cyclicly on $\CH$.

\medskip

\begin{ntn}\label{ntn:Jc}
(a)	Denote by $\JC(M)$ and $\RC(M)$ the collection of complex unitary equivalence classes of cyclic normal unital Jordan representations of $M_\sa$ and the collection of cyclic normal unital complex $^*$-representations of $M$, respectively. 
We will consider $\RC(M)\subseteq \JC(M)$ via the restrictions of normal $^*$-representations to $M_\sa$. 

\smnoind
(b) As usual, we will choose a representative $\phi$ from each class $[\phi]$ in $\JC(M)$ and denote by $\CH_\phi$ the underlying Hilbert space for $\phi$. 
We sometimes write $\phi\in \JC(M)$ instead of $[\phi]\in \JC(M)$. 
\end{ntn}

\medskip
	
\begin{defn}\label{defn:max-orth}
Let $\CS\subseteq \BP_M\setminus \{0\}$. 

\smnoind
(a) $T\subseteq \BP_M$ is said to be \emph{orthogonal} if any two distinct elements in $T$ are orthogonal. 

\smnoind
(b) An orthogonal subset $T\subseteq \CS$ is called a \emph{maximal pairwise orthogonal subset} of $\CS$ if it is not contained in a bigger orthogonal subset of $\CS$; in other words, no element in $\CS\setminus T$ is orthogonal to all elements in $T$. 

\smnoind
(c) $\CS$ is said to be  \emph{join-dense} if it satisfies
\begin{itemize}
	\item for pairwise orthogonal elements $p_1,\dots, p_n\in \CS$, one has $p_1 \vee \cdots \vee p_n \in \CS$; 
	\item for each $p\in \BP_M\setminus \{0\}$, the supremum $\bigvee \{q\in \CS:q\leq p \}$ in $\BP_M$ equals $p$. 
\end{itemize}
\end{defn}

\medskip

\begin{eg}\label{eg:CS-suff}
For any $\omega\in \KS(M)$, we denote by $\bs_\omega\in \BP_M$ the support projection of $\omega$; i.e. the smallest projection $p$ with $\omega(p) =1$. 
Then 
\begin{equation}\label{eqt:def-S-M}
	\CS_M:= \{\bs_\omega:\omega\in \KS(M) \}. 
\end{equation}
is a join-dense subset of $\BP_M\setminus \{0\}$. 
In fact, if $\omega_1,\dots, \omega_n\in \KS(M)$ with $\{\bs_{\omega_1},\dots, \bs_{\omega_n}\}$ being disjoint, then $\omega_0:= \frac{1}{n}{\sum}_{k=1}^n \omega_k\in \KS(M)$ and 
$$\bs_{\omega_1}+ \cdots + \bs_{\omega_n} = \bs_{\omega_0} \in \CS_M.$$ 
On the other hand, suppose on the contrary that there is $p\in \BP_M\setminus \{0\}$ with 
$$p_0:= \bigvee \{q\in \CS_M:q\leq p \}\lneq p.$$ 
As $p_1:=p-p_0\neq 0$, there exists $\chi\in \KS\big(p_1Mp_1\big)$.
Extend $\chi$ to an element $\omega\in \KS(M)$ that vanishes on $(1-p_1)M + p_1M(1-p_1)$. 
Then $\bs_{\omega} = \bs_\chi \leq p_1\leq p$. 
This implies that $\bs_{\omega}\leq p_0$, but this contradicts $\bs_{\omega}\leq p_1$. 
\end{eg}

\medskip

\begin{lem}\label{lem:max-orth}
Suppose that $\CS\subseteq \BP_M\setminus \{0\}$ is a  join-dense subset.

\smnoind
(a) Let $p\in \BP_M\setminus \{0\}$.
If $F$ is a maximal pairwise orthogonal subset of  $\{e\in \CS:e\leq p \}$, then $\bigvee F = p$. 

\smnoind
(b) A subset $T\subseteq \CS$ is a maximal pairwise orthogonal subset of $\CS$ if and only if $T$ is orthogonal and $\bigvee T = 1$. 
\end{lem}
\begin{proof}
(a) Set $q:=\bigvee F$. 
The maximality of $F$ implies that $p-q$ will not dominate any element in $\CS$. 
As $\CS$ is join-dense, one concludes that $p-q=0$. 

\smnoind
(b) The forward implication follows from part (a), and the backward implication is obvious. 
\end{proof}

\medskip

Let us recall from \cite[Lemma 5.4]{AS} that for a complex von Neumann algebra $M$ and $\omega_1, \omega_2\in \KS(M)$, one has
\begin{equation}\label{eqt:q-dist-vs-orth}
	\fd_M(\omega_1,\omega_2) =2\quad \text{if and only if} \quad \bs_{\omega_1} \bs_{\omega_2} = 0.
\end{equation} 
\medskip

For a map $\Phi$ from $M$ to $\KB(\CH)$ or from $M_\sa$ to $\KB(\CH)_\sa$, we define  $\Phi^\bs:\KS(M)\to \KB(\CH)$ by 
\begin{equation}\label{eqt:def-Phi-s}
\Phi^\bs(\omega):=\Phi(\bs_\omega)\qquad (\omega\in \KS(M)).
\end{equation}

\medskip

The following tells us that the assignment $\Phi\mapsto \Phi^\ba$ induces a bijection between normal unital positive complex-linear maps from $M$ to $\KB(\CH)$ and $\KB(\CH)^+$-valued q-states on $\KS(M)$ (see Definition \ref{defn:pres-Gel-sp}(a)), when $M$ has no type $\I_2$ summand.

\medskip

\begin{thm}\label{thm:ext-Mack-Glea}
Let $M\not\cong \BC$ be a complex von Neumann algebra and $\CH$ be a Hilbert space. 

\smnoind
(a) If $\Phi:M\to \KB(\CH)$ is a normal unital positive complex-linear map, then $\Phi^\bs$ is a $\KB(\CH)^+$-valued q-state on $\KS(M)$. 

\smnoind
(b) Suppose that $M$ has no type $\I_2$ summand. 
If $\alpha:\KS(M)\to \KB(\CH)^+$ is a $\KB(\CH)^+$-valued q-state, then there is a unique normal unital positive complex-linear map $\Phi:M\to \KB(\CH)$ such that $\alpha = \Phi^\bs$. 
\end{thm}
\begin{proof}
(a) Let $D$ be an ortho-dense and q-distinct subset of $\KS(M)$. 
We see from \eqref{eqt:q-dist-vs-orth} that $T:=\{\bs_\omega:\omega\in D \}$ is a maximal pairwise orthogonal subset of $\BP_M\setminus \{0\}$. 
By Lemma \ref{lem:max-orth}(b), we see that $\bigvee T =1$; i.e. $\sum_{p\in T} p = 1$. 
As $\Phi$ is positive, weak$^*$-continuous and unital, we see that 
$${\sum}_{\omega\in D} \Phi^\ba(\omega) = {\sum}_{p\in T} \Phi(p) = 1,$$
as required. 

\smnoind
(b) Since $\CS_M$ is a join-dense subset (see Example \ref{eg:CS-suff}) and $M$ is the norm closed complex-linear span of $\BP_M$, we know  that the weak$^*$-continuous map $\Phi$ as in the statement is unique (if it exists). 
To establish the existence of $\Phi$, we first claim that $\alpha$ induces a map $\beta: \CS_M\to \KB(\CH)^+$ satisfying
$$\beta(\bs_\omega) = \alpha(\omega) \qquad (\omega\in \KS(M)).$$ 
In fact, for each $e\in \CS_M$, there exists $\omega\in \KS(M)$ with $e = \bs_\omega$, and we set 
\begin{equation}\label{eqt:def-beta}
\beta(e): = \alpha(\omega).
\end{equation}
In order to verify that $\beta$ is well-defined, we assume $\omega'\in \KS(M)$ to be another element satisfying $e = \bs_{\omega'}$. 
Consider a subset $E\subseteq \KS(M)$ with $E\cup \{\omega\}$ being an ortho-dense and q-distinct subset of $\KS(M)$. 
Then \eqref{eqt:q-dist-vs-orth} ensures that $E \cup \{\omega'\}$ is an ortho-dense and q-distinct subset of $\KS(M)$ as well.
By the assumption of $\alpha$, we have 
$$\alpha(\omega) = 1 - {\sum}_{\phi\in E} \alpha(\phi) = \alpha(\omega'),$$
(here, ${\sum}_{\phi\in E} \alpha(\phi)$ is defined to be $0$ when $E$ is the empty set). 
Hence, $\beta$ is well-defined. 

Our second claim is that 
$${\sum}_{e\in S}\beta(e) = 1, \text{ if $S$ is a maximal pairwise orthogonal subset of $\CS_M$}.$$ 
Indeed, for each $e\in \CS_M$, we fix one element $\omega_e\in \KS(M)$ with $\bs_{\omega_e} = e$.
Note that
$$E(S):=\{\omega_e:e\in S \}$$ 
is an ortho-dense and q-distinct subset  of $\KS(M)$. 
Hence, 
$${\sum}_{e\in S} \beta(e) = {\sum}_{\omega\in E(S)} \alpha(\omega) = 1.$$ 
This establishes our second claim. 

Let us fix $\psi\in \KS(\KB(\CH))$.
For any $p\in \BP_M\setminus \{0\}$, we put $\CS_M[p]:=\{e\in \CS_M:e\leq p \}$, and 
\begin{equation}\label{eqt:def-bar-mu}
	\beta^\psi(p) := \sup\, \psi\big(\beta\big(\CS_M[p]\big)\big)\in \RP. 
\end{equation}
It is obvious that 
\begin{equation}\label{eqt:beta-psi=psi-circ-beta}
\beta^\psi|_{\CS_M} = \psi\circ \beta.
\end{equation}

Our third claim is that 
\begin{equation}\label{eqt:check-nu-basic}
	{\sum}_{p\in T} \beta^\psi(p) = 1, \text{ if $T$ is a maximal pairwise orthogonal subset of $\BP_M\setminus \{0\}$}.
\end{equation}
In fact, consider $\epsilon >0$, $n\in \BN$ and distinct elements $p_1, \dots, p_n\in T$.
For $i=1,\dots, n$, there exists $e_i\in \CS_M[p_i]$ with $\beta^\psi(p_i) - \psi(\beta(e_i)) < \epsilon/n$. 
Since $p_1,\dots,p_n$ are orthogonal, we know that $e_1,\dots, e_n$ are orthogonal. 
By expanding $\{e_1,\dots, e_n\}$ to a maximal pairwise orthogonal subset of $\CS_M$, we see from the second claim above that 
$${\sum}_{i=1}^n\psi(\beta(e_i))\leq 1.$$ 
Hence, ${\sum}_{i=1}^n \beta^\psi(p_i)\leq 1 + \epsilon$ for every $\epsilon >0$. 
This gives ${\sum}_{i=1}^n \beta^\psi(p_i)\leq 1$. 
As ${\sum}_{p\in T}\beta^\psi(p)$ is the supremum of all such ${\sum}_{i=1}^n \beta^\psi(p_i)$, we see that 
\begin{equation}\label{eqt:sum-beta-psi-p}
{\sum}_{p\in T}\beta^\psi(p) \leq 1. 
\end{equation}

Conversely, for each $p\in T$, we fix a maximal pairwise orthogonal subset $F^p$ of $\CS_M[p]$. 
Lemma \ref{lem:max-orth}(a) tells us that 
$$p=\bigvee F^p.$$ 
Consequently, $\bigvee \bigcup_{p\in T} F^p = \bigvee T = 1$ (the latter equality follows from Lemma \ref{lem:max-orth}(b)).
Hence, $\bigcup_{p\in T} F^p$ is a maximal pairwise orthogonal subset of $\CS_M$. 
By the second claim above and \eqref{eqt:sum-beta-psi-p}, we have
\begin{align*}\label{eqt:bigvee-mu-S}
	1 = {\sum}_{e\in {\bigcup}_{p\in T} F^p} \psi(\beta(e))
	&  = {\sum}_{p\in T} {\sum}_{e\in F^p}  \psi(\beta(e))
	= {\sum}_{p\in T} \psi\Big({\sum}_{e\in F^p}  \beta(e)\Big)\\
	& = {\sum}_{p\in T} {\sup}\Big\{\psi\Big(\beta\Big({\sum}_{e\in E}  e\Big)\Big): E \text{ is a finite subset of } F_p \Big\}\\ 
	& \leq {\sum}_{p\in T} \beta^\psi(p)
	\ \leq\ 1. 
\end{align*}
This establishes our third claim.

Furthermore, we will establish that 
\begin{equation}\label{eqt:check-nu}
	\text{$\beta^\psi\big(\bigvee F\big) = {\sum}_{p\in F} \beta^\psi(p)$, for each orthogonal subset $F\subseteq \BP_M\setminus \{0\}$.}
\end{equation}
Indeed, let us put $s_0:= \bigvee F$. 
If $s_0 = 1$, then $F$ is a maximal pairwise orthogonal subset of $\BP_M\setminus \{0\}$, and \eqref{eqt:check-nu-basic} implies 
$${\sum}_{p\in F} \beta^\psi(p)=1 = \beta^\psi(1)$$ 
(observe that $\{1\}$ is a maximal pairwise orthogonal subset of $\BP_M\setminus \{0\}$ as well).
Assume that $s_0 \neq 1$.
Then $\{s_0, 1-s_0\}$ is a maximal pairwise orthogonal subset of $\BP_M\setminus \{0\}$, and \eqref{eqt:check-nu-basic} gives
\begin{equation}\label{eqt:1-q}
	1 = \beta^\psi(s_0)  + \beta^\psi(1-s_0).
\end{equation} 
On the other hand, as $F\cup \{1-s_0\}$ is also a maximal pairwise orthogonal subset of $\BP_M\setminus \{0\}$, one has  
$$1 - \beta^\psi(s_0) + {\sum}_{p\in F} \beta^\psi(p)  =  1$$ 
(see \eqref{eqt:check-nu-basic} and \eqref{eqt:1-q}). 
This means that \eqref{eqt:check-nu} holds.

Now, let us also set $\beta^\psi(0) := 0$.  
If $p,q\in \BP_M$ satisfying $pq = 0$, then \eqref{eqt:check-nu} tells us that  
$$\beta^\psi(p+q) = \beta^\psi(p) + \beta^\psi(q).$$
As $M$ has no type $\I_2$ summand, the solution of the Mackey-Gleason problem (see, e.g., \cite{BW92}) ensures that 
\begin{equation}\label{eqt:def-Phi-psi}
\text{$\beta^\psi$ extends to a bounded complex-linear map $\Phi^\psi: M \to \BC$}
\end{equation}
and we have $\Phi^\psi(1) = \beta^\psi(1) = 1$. 
Since the positive linear span of $\BP_M$ is norm dense in $M^+$, we see that $\Phi^\psi$ is a state on $M$. 
Moreover, \eqref{eqt:check-nu} tells us that $\Phi^\psi$ is additive on orthogonal families of projections.
These mean that  
\begin{equation}\label{eqt:Phi-psi}
\Phi^\psi\in \KS(M) \qquad (\psi\in \KS(\KB(\CH))). 
\end{equation}

Denote by $\KB(\CH)_*^+$ the set of all normal positive linear functionals on $\KB(\CH)$. 
We set $\Phi^0 := 0$ and $\Phi^{\phi}:= \|\phi\| \Phi^{\phi/\|\phi\|}$ for each $\phi\in \KB(\CH)_*^+\setminus \{0\}$.
Then \eqref{eqt:beta-psi=psi-circ-beta} produces
$$\Phi^{\phi}(e) = \|\phi\| \beta^{\phi/\|\phi\|}(e) =\phi(\beta(e)) \qquad (e\in \CS_M).$$
Consider $\phi_1,\phi_2\in \KB(\CH)_*^+$. 
The above ensures that 
$$\Phi^{t\phi_1}(e) = t \Phi^{\phi_1}(e)\quad \text{and} \quad \Phi^{\phi_1+\phi_2}(e) = \Phi^{\phi_1}(e) + \Phi^{\phi_2}(e) \qquad (t\in \RP, e\in \CS_M).$$ 
Fix $a\in M$. 
Since the complex-linear span of $\CS_M$ is weak$^*$-dense in $M$ and both $\Phi^{\phi_1}$ and $\Phi^{\phi_2}$ are weak$^*$-continuous, one knows that  $$\Phi^{t\phi_1}(a) = t \Phi^{\phi_1}(a) \quad \text{and} \quad \Phi^{\phi_1+\phi_2}(a) = \Phi^{\phi_1}(a) + \Phi^{\phi_2}(a).$$ 
On the other hand, \eqref{eqt:Phi-psi} tells us that 
$$|\Phi^\phi(a)| = \|\phi\|\, \big|\Phi^{\phi/\|\phi\|}(a)\big| \leq \|\phi\|\, \|a\|  \qquad \big(\phi\in \KB(\CH)_*^+\setminus \{0\}\big).$$
Consequently, the affine function $\phi\mapsto \Phi^\phi(a)$ from $\KB(\CH)_*^+$ to $\BC$ extends to a bounded linear functional on the predual $\KB(\CH)_*$.  
This produces an element $\Phi(a)\in \KB(\CH)$ satisfying
\begin{equation}\label{eqt:Phi-Phi-psi}
\psi(\Phi(a)) = \Phi^\psi(a) \qquad (\psi\in \KS(\KB(\CH))).
\end{equation}
It is easy to see that $\Phi:M\to \KB(\CH)$ is a complex-linear map, and it is positive as well as weak$^*$-continuous because of \eqref{eqt:Phi-psi} and \eqref{eqt:Phi-Phi-psi}. 
Finally, since 
$$\psi(\Phi(\bs_\omega)) = \Phi^\psi(\bs_\omega) = \beta^\psi(\bs_\omega) = \psi(\beta(\bs_\omega)) = \psi(\alpha(\omega)) \qquad (\omega\in \KS(M),\psi\in \KS(\KB(\CH)))$$ 
(see \eqref{eqt:beta-psi=psi-circ-beta}), we have  $\alpha = \Phi^\bs$.
\end{proof}

\medskip

Every element $\phi\in \KS(M)$ is a map from $M$ to $\BC$, and \eqref{eqt:def-Phi-s} gives a function $\phi^\bs:\KS(M)\to \BC$. 
Theorem \ref{thm:ext-Mack-Glea}(a) tells us that $\phi^\bs$ belongs to the diametral dual $\KS(M)^\#$  (see Definition \ref{defn:pres-Gel-sp}(b)). 
Hence, the assignment $\phi\mapsto \phi^\bs$ is a map from $\KS(M)$ to  $\KS(M)^\#$. 
As noted in the second paragraph following Definition \ref{defn:pres-Gel-sp}, the diameter of $(\KS(M)^\#, \fd_M^\#)$ is dominated by $1$. 

\medskip

We have the following ``self-dual property'' for $\KS(M)$. 

\medskip

\begin{cor}\label{cor:normal-st}
	Let $M\neq \BC$ be a complex von Neumann algebra. 

\smnoind
(a) $\phi\mapsto \phi^\bs$ is an injection from $\KS(M)$ onto $\KS(M)^\#$ such that for $\phi,\psi\in \KS(M)$, one has $\fd_M(\phi,\psi) = 2$ if and only if $\fd_M^\#(\phi^\bs,\psi^\bs) = 1$. 

\smnoind
(b) If $M$ has no $\I_2$ summand, then the assignment in part (a) is surjective as well. 
\end{cor}
\begin{proof}
(a) Theorem \ref{thm:ext-Mack-Glea}(a) tells us that $\phi\mapsto \phi^\bs$ is well-defined.
Suppose that $\phi,\psi\in \KS(M)$ with $\phi^\bs = \psi^\bs$. 
As $\CS_M$ is join-dense (see Example \ref{eg:CS-suff}) and both $\phi$ and $\psi$ are normal states, we know that $\phi|_{\BP_M} = \psi|_{\BP_M}$. 
Hence, the weak$^*$-density of the linear span of $\BP_M$ implies $\phi = \psi$.

If $\|\phi - \psi\| = 2$, we learn from \eqref{eqt:q-dist-vs-orth} that $\bs_\phi\bs_\psi = 0$, which ensures that 
$$\fd_M^\#(\phi^\bs,\psi^\bs) \geq |\phi(\bs_\phi) - \psi(\bs_\phi)| = 1.$$ 
Conversely, suppose that $\fd_M^\#(\phi^\bs,\psi^\bs) = 1$. 
Denote by $\BB_{M^+}$ the intersection of $M^+$ with the closed unit ball of $M$. 
As 
$$1 = {\sup}_{\omega\in \KS(M)}|\phi^\bs(\omega) - \psi^\bs(\omega)|  = {\sup}_{e\in \CS_M}|\phi(e) - \psi(e)| \leq  {\sup}_{u\in \BB_{M^+}}|\phi(u) - \psi(u)| \leq 1,$$
the weak$^*$-compactness of $\BB_{M^+}$ and the weak$^*$-continuity of $\phi-\psi$ produce $v\in \BB_{M^+}$ satisfying $|\phi(v) - \psi(v)| = 1$. 
In this case, 
$$\text{either}\quad  \phi(v) =1\text{ and }\psi(v) = 0\quad  \text{or} \quad \phi(v) =0\text{ and }\psi(v) = 1.$$ 
Without loss of generality, we assume that $\phi(v) =1$ and $\psi(v) = 0$. 
This tells us that  $\phi(\bs_v) = 1$, where $\bs_v$ is the support projection of $v$, 
which implies $\bs_\phi\leq \bs_v$. 
Moreover, as $v\bs_\psi = 0$,  
we see that $\bs_v\bs_\psi = 0$, which gives $\bs_v \leq 1 - \bs_\phi$. 
Thus, we know from \eqref{eqt:q-dist-vs-orth} that $\|\phi - \psi\| = 2$. 

\smnoind
(b) The surjectivity follows from Theorem \ref{thm:ext-Mack-Glea}(b). 
\end{proof}

\medskip

\begin{rem}\label{rem:normal-st}
We say that a bounded metric space $(X,\fd)$ is \emph{self-dual} if there is a bijection from $X$ onto $X^\#$ preserving the corresponding diametral relations, given by $\fd$ and $\fd^\#$, respectively (i.e., preserving the ortho-set structures). 
Corollary \ref{cor:normal-st} means that $(\KS(M),\fd_M)$ is a self-dual metric space. 
\end{rem}

\medskip

\begin{prop}\label{prop:cyc-rep}
Let $M\neq \BC$ be a complex von Neumann algebra, and $\CH$ be a Hilbert space. 

\smnoind
(a) Suppose that $\Psi:M_\sa\to \KB(\CH)_\sa$ is a normal unital Jordan representation. 
Then $\Psi^\bs$  is an ortho-representation of  $\KS(M)$. 
If, in addition, $\Psi$ is cyclic, then so is $\Psi^\bs$. 

\smnoind
(b) If $\mu:\KS(M)\to \BP_\CH$ is an ortho-representation of $\KS(M)$, then it is a $\BP_\CH$-valued q-state. 

\smnoind
(c) Suppose that $M$ has no type $\I_2$ summand, and $\alpha:\KS(M)\to \BP_\CH$ is a $\BP_\CH$-valued q-state. 
There is  a unique normal unital Jordan representation $\hat \alpha:M_\sa\to \KB(\CH)_\sa$ satisfying $\hat \alpha^\bs= \alpha$. 
If, in addition, $\alpha$ is cyclic, then so is $\hat \alpha$. 
\end{prop}
\begin{proof}
(a) For $\omega_1, \omega_2\in \KS(M)$ with $\fd_M(\omega_1,\omega_2) = 2$, Relation \eqref{eqt:q-dist-vs-orth} implies $\Psi^\bs({\omega_1})\Psi^\bs({\omega_2}) = 0$. 
Let $E$ be an ortho-dense subset of $\KS(M)$, and set  
$$E_\bs:= \{\bs_\omega:\omega\in E\}.$$ 
If $\bigvee E_\bs \neq 1$, then there exists $\omega_0\in \KS(M)$ with $\bs_{\omega_0} \leq 1 - \bigvee E_\bs$ (as $\CS_M$ is a join-dense subset; see Example \ref{eg:CS-suff}), and \eqref{eqt:q-dist-vs-orth} gives the contradiction that $\fd_M(\omega_0, \omega) = 2$ for each $\omega\in E$.  
Hence, $\bigvee E_\bs = 1$. 
Since $\Psi$ is a normal unital Jordan homomorphism, we have  
$${\bigvee}_{\omega\in E} \Psi^\bs(\omega) = {\bigvee}_{e\in E_\bs} \Psi(e) = 1.$$ 
In other words, $\Psi^\bs$ is an ortho-representation of $\KS(M)$. 

Suppose that $\Psi$ is cyclic.
Let $A$ be the complex $^*$-subalgebra generated by $\Psi^\bs (\KS(M)) = \Psi(\CS_M)$, and $\overline{A}^{SOT}$ be the closure of $A$ under the strong operator topology. 
Since $\CS_M$ is a join-dense subset and $\Psi$ is normal, we have $\Psi(\BP_M)\subseteq \overline{A}^{SOT}$ (see Lemma \ref{lem:max-orth}(a)), and hence the complex $^*$-subalgebra generated by $\Psi(M_\sa)$ is a subset of $\overline{A}^{SOT}$ (as $M_\sa$ is the norm closed real-linear span of $\BP_M$). 
The cyclic assumption of $\Psi$ then tells us that $\overline{A}^{SOT}$ acts cyclicly on $\CH$. 
It follows that $A$ acts cyclicly on $\CH$, and $\Psi^\bs$ is a cyclic ortho-representation. 

\smnoind
(b) Let $D$ be an ortho-dense and q-distinct subset of $\KS(M)$. 
As $\mu$ is an ortho-representation, we see that $\mu(\omega_1)\mu(\omega_2) = 0$ when $\omega_1,\omega_2\in D$ are distinct. 
Hence, ${\sum}_{\omega\in D} \mu(\omega) = {\bigvee}_{\omega\in D} \mu(\omega) = 1$.

\smnoind
(c) It follows from Theorem \ref{thm:ext-Mack-Glea}(b) that there is a unique normal unital positive complex-linear map $\Phi:M\to \KB(\CH)$ such that $\alpha = \Phi^\bs$. 
For $\psi\in \KS(\KB(\CH))$, let $\beta^\psi:\BP_M\setminus \{0\}\to \RP$ be as defined in \eqref{eqt:def-bar-mu} (see also \eqref{eqt:def-beta}). 
Then we know from  \eqref{eqt:Phi-Phi-psi} and \eqref{eqt:def-Phi-psi} that 
$$\psi\circ \Phi|_{\BP_M\setminus \{0\}} = \Phi^\psi|_{\BP_M\setminus \{0\}}= \beta^\psi.$$ 
Thus, \eqref{eqt:check-nu-basic} implies that 	${\sum}_{p\in T} \Phi(p) = 1$, when $T\subseteq \BP_M\setminus \{0\}$ is a maximal pairwise orthogonal subset.
Consequently, for $p,q\in \BP_M\setminus \{0\}$ with $pq=0$, by expanding $\{p,q\}$ to a maximal pairwise orthogonal subset of $\BP_M\setminus \{0\}$, we see that \begin{equation}\label{eqt:disj}
\Phi(p)\Phi(q) = 0,
\end{equation}
because $\Phi(p),\Phi(q)\in \BP_\CH$ and satisfy $\Phi(p) + \Phi(q) \leq 1$.
By approximating elements in $M_\sa$ in norm using real-linear combinations of disjoint projections, we learn from \eqref{eqt:disj} that  $\Phi$ is a $^*$-linear map  with 
$$\Phi(a^2) = \Phi(a)^2\qquad (a\in M_\sa).$$
From this, as well as the linearity, we see that $\hat{\alpha} := \Phi|_{M_\sa}$ is a unital normal Jordan representation such that $\hat{\alpha}^\bs= \alpha$.

Finally, suppose that $\alpha$ is cyclic. 
Since the complex $^*$-subalgebra generated by $\hat{\alpha}(M_\sa)$ contains the complex $^*$-subalgebra generated by $\hat{\alpha}(\CS_M) = \alpha(\KS(M))$ (see \eqref{eqt:def-S-M}), we know that $\hat{\alpha}$ is a cyclic Jordan representation of $M_\sa$. 
\end{proof}

\medskip

\begin{rem}
(a) Proposition \ref{prop:cyc-rep} gives bijective correspondences between the set of normal unital Jordan representations of $M_\sa$ on $\CH$, the set of $\BP_\CH$-valued q-states on $\KS(M)$ and the set of 
ortho-representations of $\KS(M)$ on $\CH$. 

\smnoind
(b) Let $(X,\fd_X)$  be a metric space with diameter $2$, and $\CH$ be a Hilbert space. 
As in the proof of Proposition \ref{prop:cyc-rep}(b), every ortho-representation of $X$ on $\CH$ is a $\BP_\CH$-valued q-state on $X$. 
However, there is no reason to believe that the converse holds in general. 
\end{rem}

\medskip

\begin{eg}
Let $A$ be the $C^*$-algebra $C([0,1])$ of continuous complex functions on the closed interval $[0,1]$.
Proposition \ref{prop:cyc-rep} tells us that cyclic ortho-representations of $(\KS(A^{**}), \fd_{A^{**}})$ correspond bijectively to cyclic complex  $^*$-representations of $C([0,1])$.

On the other hand,  
suppose that $S_\mathbf{p}(A)\subseteq \KS(A^{**})$ is the subset consisting of pure states of $A$.
As shown in \cite{Ng-Gelf-transf}, ortho-representations of $(S_\mathbf{p}(A), \fd_{A^{**}})$ correspond bijectively to normal unital complex  $^*$-representations of the atomic part $\ell_\infty\big([0,1]; \BC\big)$ of $A^{**}$. 
\end{eg}

\medskip

The following is a direct consequence of Proposition \ref{prop:cyc-rep}.

\medskip

\begin{cor}\label{cor:cyc-Jord-rep}
Suppose that $M\not\cong \BC$ is a complex von Neumann algebra with no type $\I_2$ summand.
The map $\kappa_M:\JC(M) \to \RCC(\KS(M))$ (see Notation \ref{ntn:Jc}(a)) given by 
$$\kappa_M([\phi]):= [\phi^\bs]^\BC\qquad ([\phi]\in \JC(M))$$ 
is a well-defined bijection, and its inverse is the assignment $[\mu]^\BC \mapsto [\hat \mu]$ (see Proposition \ref{prop:cyc-rep}(c)). 
\end{cor}

\medskip

Proposition \ref{prop:cyc-rep} also gives a normal unital Jordan homomorphism 
$$\Theta^M: M_\sa\to {\bigoplus}_{\mu\in \RCC(\KS(M))}^{\ell_\infty} \KB(\CH_\mu)_\sa$$ 
with 
$\Theta^M(a) := \big(\hat \mu(a)\big)_{\mu \in \RCC(\KS(M))}$ ($a\in M_\sa$).

\medskip

Let us also denote by $\vN_\BC(\KS(M))$ the complex von Neumann subalgebra of ${\bigoplus}_{\mu\in \RCC(X)}^{\ell_\infty} \KB(\CH_\mu)$  generated by $\BP^{\KS(M)}$. 

\medskip

\begin{thm}\label{thm:recover-J}
Let $M\not\cong \BC$ be a complex von Neumann algebra with no type $\I_2$ summand. 
Suppose that $\BP^{\KS(M)}$, $\JW(\KS(M))$ and $\vN_\BR(\KS(M))$ are as in Definition \ref{defn:quan-funct}.

\smnoind
(a) $\Theta^M: M_\sa\to \JW(\KS(M))$ is a  normal unital Jordan isomorphism. 
Moreover, $\JW(\KS(M))$ coincides with the weak$^*$-closed real-linear span of $\BP^{\KS(M)}$. 

\smnoind
(b) $\vN_\BC(\KS(M))$ is the \emph{universal complex von Neumann algebra} of the $JW$-algebra $M_\sa$, in the sense that for every normal unital Jordan representation $\Phi: M_\sa \to \KB(\CH)_\sa$, there is a unique normal unital complex $^*$-representation $\tilde \Phi: \vN_\BC(\KS(M))\to \KB(\CH)$ satisfying $\tilde \Phi\circ \Theta^M = \Phi$. 

\smnoind
(c) If $M$ has no type $\I_1$ summand either, then there is a unique normal unital real $^*$-isomorphism $\Gamma^M:M \to \vN_\BR(\KS(M))$ satisfying $\Gamma^M|_{M_\sa} = \Theta^M$. 
\end{thm}
\begin{proof}
Let us consider the universal normal unital Jordan homomorphism
$$\check \Theta^M:= {\bigoplus}_{\phi\in \JC(M)}^{\ell_\infty} \phi: M_\sa \to {\bigoplus}_{\phi\in \JC(M)}^{\ell_\infty} \KB(\CH_\phi)_\sa.$$
By Proposition \ref{prop:cyc-rep} and Corollary \ref{cor:cyc-Jord-rep}, we may identify $\check \Theta^M$ with   
$\Theta^M$, under which, $\BP^{\KS(M)}$ coincides with
\begin{equation}\label{eqt:def-check-P}
\check \BP^{\KS(M)} := \big\{\big(\phi(e)\big)_{\phi\in \JC(M)}:e\in \CS_M \big\}\subseteq \BP_{{\bigoplus}_{\phi\in \JC(M)}^{\ell_\infty} \KB(\CH_\phi)}.
\end{equation}
Hence, under this identification, $\JW(\KS(M))$, $\vN_\BR(\KS(M))$ and $\vN_\BC(\KS(M))$ are, respectively, the $JW$-subalgebra, the real von Neumann subalgebra and the complex von Neumann subalgebra of ${\bigoplus}_{\phi\in \JC(M)}^{\ell_\infty} \KB(\CH_\phi)$ generated by $\check \BP^{\KS(M)}$. 

\smnoind
(a) Let $V\subseteq {\bigoplus}_{\phi\in \JC(M)}^{\ell_\infty} \KB(\CH_\phi)_\sa$ be the weak$^*$-closed real-linear span of $\check \BP^{\KS(M)}$. 
Then $V\subseteq \JW(\KS(M))$. 
It suffices to verify that $\check \Theta^M$ is injective, and that 
\begin{equation}\label{eqt:check-BP}
\check \BP^{\KS(M)} \subseteq \check \Theta^M(M_\sa) \subseteq V,
\end{equation}
because $\check \Theta^M(M_\sa)$ will then be a $JW$-subalgebra of $\JW(\KS(M))$ containing its generating set $\check \BP^{\KS(M)}$.  

Indeed, it follows from $\RC(M)\subseteq \JC(M)$ (see Notation \ref{ntn:Jc}(a)) that $\check \Theta^M$ is injective. 
Moreover, since every $\phi\in \JC(M)$ is normal and $\CS_M\subseteq \BP_M\setminus \{0\}$ is a join-dense subset, one knows that (see Lemma \ref{lem:max-orth}(a)) 
$$\check \BP^{\KS(M)} \subseteq \big\{(\phi(p))_{\phi\in \JC(M)}:p\in \BP_M \big\}\subseteq V.$$
The equality  $\big\{\check \Theta^M(p): p\in \BP_M\big\} = \big\{(\phi(p))_{\phi\in \JC(M)}:p\in \BP_M \big\}$ then implies the inclusions in \eqref{eqt:check-BP}, since elements in $M_\sa$ can be approximated in norm by real-linear combinations of finite subsets of $\BP_M$. 

\smnoind
(b) The uniqueness of $\tilde \Phi$ follows from $\Theta^M(M_\sa)= \JW(\KS(M))$ (see part (a) above) as well as the fact that $\JW(\KS(M))$ (which contains $\BP^{\KS(M)}$) will generate the complex von Neumann algebra $\vN_\BC(\KS(M))$. 
On the other hand, since 
$$\Theta^M(\bs_\omega) = p_{\KS(M)}(\omega) \qquad (\omega\in \KS(M))$$
(see \eqref{eqt:def-p-X} and the definition of $\Theta^M$), and $M$ is the weak$^*$-closed complex-linear span of the join-dense subset $\CS_M$ (see Lemma \ref{lem:max-orth}(a)), the existence of $\tilde \Phi$ follows from Proposition \ref{prop:cyc-rep} and the proof of Proposition \ref{prop:univ-JW} (more precisely, the claim concerning $\vN_\BC(X)$).  

\smnoind
(c) Note that the complexification $\check \Theta^M_\BC:M\to  \KB\big({\bigoplus}_{\phi\in \JC(M)}^{\ell_\infty} \CH_\phi\big)$ of $\check \Theta^M$ is an injective normal unital Jordan $^*$-representation of $M$. 

By \cite[Theorem 3.3]{Storm} (see also \cite[Theorem 10]{Kad51}), one can find a central projection $z$ in the complex von Neumann subalgebra generated by  $\check \Theta^M_\BC(M)$ such that $x\mapsto z \check \Theta^M_\BC(x)$ is a $^*$-homomorphism and $x\mapsto (1-z) \check \Theta^M_\BC(x)$ is a $^*$-anti-homomorphism. 
Let us define 
$$\Gamma^M(x) := z \check \Theta^M_\BC(x) + (1-z) \check \Theta^M_\BC(x^*) \qquad (x\in M).$$
Since $\check \Theta^M_\BC$ is injective,  $\Gamma^M$ is an injective normal real $^*$-homomorphism with $\Gamma^M(a) = \check \Theta^M(a)$ for each $a\in M_\sa.$ 

Since $M_\sa$ is the weak$^*$-closed real-linear span of the join-dense subset $\CS_M$, and the real von Neumann subalgebra generated by $M_\sa$ is $M$ itself (see Proposition \ref{real-von-Neum-subalg}), we see that $M$ is the real von Neumann subalgebra of itself generated by $\CS_M$.
Consequently, $\Gamma^M(M)$ is the real von Neumann subalgebra generated by 
$$\Gamma^M(\CS_M) = \check \Theta^M(\CS_M) = \check\BP^{\KS(M)}$$ 
(see \eqref{eqt:def-check-P}).
In other words,
$\Gamma^M(M) = \vN_\BR(\KS(M))$. 
\end{proof}

\medskip

The following examples tell us that Theorem \ref{thm:recover-J} fails when $M=\BM_2$, and Theorem \ref{thm:recover-J}(c) also fails when $M = \BC^2$.

\medskip

\begin{eg}\label{eg:counter-main}
(a) Recall that $(\KS(\BM_2), \fd_{\BM_2})$ can be identified with the closed unit ball $\BB^3$ of $\BR^3$ when the latter is equipped with the Euclidean metric $\fd$.
In this case, $\delta(\BB^3)$ is identified with the unit sphere $\BS^2$. 
Thus, by Lemma \ref{lem:JWX=JWdX}(c), 
$$\JW(\KS(\BM_2)) \cong \JW(\BS^2) \quad \text{and} \quad \vN_\BR(\KS(\BM_2)) \cong \vN_\BR(\BS^2).$$ 

For $x, y\in \BS^2$, one has  $\fd(x, y) = 2$ if and only if $x = -y$. 
Moreover, $E\subseteq \BS^2$ is an ortho-dense subset if and only if it has more than one point. 
Consider $\BP_{\BM_2}^1$ to be the set of rank one projections in $\BP_{\BM_2}$. 
If $\mu:\BS^2 \to \BP_{\BM_2}^1$ is a bijection satisfying $\mu(-x) = 1-\mu(x)$ for each $x\in \BS^2$, then $\mu$ is an ortho-representation of $\BS^2$ and it is cyclic (because $\mu$ is surjective). 
Thus, $\RCC(\BS^2)$ is an infinite set. 
By Proposition \ref{prop:univ-JW}(a),  there are infinitely many non-equivalent unital Jordan representations of $\JW(\BS^2)$ on $\BC^2$. 
Consequently, $\JW(\KS(\BM_2))\not\cong (\BM_2)_\sa$. 

In the same way, one can find infinitely many non-equivalent unital real $^*$-representations of $\vN_\BR(\BS^2)$ on $\BC^2$, and we know that $\vN_\BR(\KS(\BM_2))\not\cong \BM_2$ as a real $^*$-algebra. 

Furthermore, there are infinitely many non-equivalent unital complex $^*$-representations of $\vN_\BC(\BS^2)$ on $\BC^2$ (see the claim concerning $\vN_\BC(X)$ in the proof of Proposition \ref{prop:univ-JW}).
However, the universal complex von Neumann algebra of $(\BM_2)_\sa$ is $\BM_2\oplus \BM_2$, and so is different from $\vN_\BC(\KS(\BM_2))$. 

\smnoind
(b) Obviously, $\KS(\BC^2) = \big\{(t,1-t): t\in [0,1] \big\}\subseteq \BR \oplus^{\ell_1}\BR$. 
Hence, $\delta(\KS(\BC^2)) = \big\{(1,0), (0,1) \big\}$. 
We then learn from Example \ref{eg:JW-met}(a) and Lemma \ref{lem:JWX=JWdX}(c) that 
$$\vN_\BR\big(\KS(\BC^2)\big) = \vN_\BR\big(\delta(\KS(\BC^2))\big) = \BR^2.$$
Thus, $\vN_\BR\big(\delta(\KS(\BC^2))\big) $ is not real $^*$-isomorphic to $\BC^2$. 
\end{eg}

\medskip

Finally, we will consider how one can recover the complex von Neumann algebra structure of $M$ from certain extra structure. 
For a subset $S\subseteq \RCC(X)$, we denote 
$$\Psi_S: {\bigoplus}_{\mu\in \RCC(X)}^{\ell_\infty} \KB(\CH_\mu) \to {\bigoplus}_{\nu\in S}^{\ell_\infty} \KB(\CH_\nu)$$
to be the truncation map. 

\medskip

\begin{cor}\label{cor:recover-alg}
Suppose that $M\not\cong \BC$ is a complex von Neumann algebra with no type $\I_2$ summand. 
Let $\RC(M)$, $\JC(M)$ and $\kappa_M$ be as in Notation \ref{ntn:Jc}(a) and Corollary \ref{cor:cyc-Jord-rep}.  
Denote 
$$\JWS(\KS(M)):= \JW(\KS(M))+\mi \ \! \JW(\KS(M)).$$ 

\smnoind
(a) $\Psi_{\kappa_M(\RC(M))}\big(\JW^*(\KS(M))\big)$ is a complex von Neumann algebra that is complex linear $^*$-isomorphic to $M$. 

\smnoind
(b) If $N$ is a complex von Neumann algebra that is real linear $^*$-isomorphic to $M$, there is a subset $S_N\subseteq \RCC(M)$ such that $\Psi_{S_N}\big(\JW^*(\KS(M))\big)$ is complex $^*$-isomorphic to $N$. 
\end{cor}
\begin{proof}
(a) Let $\Upsilon^M$ be the complexification  of $\Psi_{\kappa_M(\RC(M))}\circ \Theta^M:M_\sa \to {\bigoplus}_{\nu\in \kappa_M(\RC(M))}^{\ell_\infty} \KB(\CH_\nu)_\sa$. 
Then Theorem \ref{thm:recover-J}(a) gives 
$$\Upsilon^M(M) = \Psi_{\kappa_M(\RC(M))}\big(\Theta^M(M_\sa)\big) + \mi \ \!  \Psi_{\kappa_M(\RC(M))}\big(\Theta^M(M_\sa)\big) = \Psi_{\kappa_M(\RC(M))}\big(\JWS(\KS(M))\big).$$ 
On the other hand, as in the proof of Theorem \ref{thm:recover-J}, the Jordan homomorphism $\Theta^M$ can be identified, via $\kappa_M$, with 
$$\check \Theta^M:{\bigoplus}_{\phi\in \JC(M)} \phi: M_\sa \to {\bigoplus}_{\phi\in \JC(M)}^{\ell_\infty} \KB(\CH_\phi)_\sa.$$
Under this identification,  $\Upsilon^M$ becomes  the faithful normal unital complex $^*$-homomorphism  
$$\check \Upsilon^M: {\bigoplus}_{\pi\in \RC(M)} \pi: M \to {\bigoplus}_{\pi\in \RC(M)}^{\ell_\infty} \KB(\CH_\pi).$$
Consequently, $\Psi_{\kappa_M(\RC(M))}\big(\JWS(\KS(M))\big) = \Upsilon^M(M)$ is a complex von Neumann subalgebra that is complex linear $^*$-isomorphic to $M$. 

\smnoind
(b) Since $N$ is real linear $^*$-isomorphic to $M$, it is complex linear Jordan $^*$-isomorphic to $M$.  
Thus, $N$ will not have a type $\I_2$ summand either.
Suppose that $\Phi: N_\sa\to M_\sa$ is a Jordan isomorphism.
The predual map $\Phi_*$ induces a bijective isometry from $\KS(M)$ onto $\KS(N)$, which in turn induces a canonical bijection
$$\tilde \Phi: \RCC(\KS(N)) \to \RCC(\KS(M))$$
 through composition.   
Now, if $S_N := \tilde \Phi(\kappa_N(\RC(N)))$, then it follows from part (a) above that 
$$N \cong \Psi_{\kappa_N(\RC(N))}\big(\JW^*(\KS(N))\big) \cong \Psi_{S_N}\big(\JW^*(\KS(M))\big)$$
as complex von Neumann algebras. 
\end{proof}

\bigskip




\end{document}